\documentclass[letterpaper, 10 pt, conference]{ieeeconf}  

\IEEEoverridecommandlockouts                              

\usepackage{graphics} 
\usepackage{epsfig} 
\usepackage{mathptmx} 
\usepackage{times} 
\usepackage{amsmath} 
\usepackage{amssymb}  

\usepackage{hyperref}
\usepackage{comment}
\usepackage[english]{babel}
\usepackage[T1]{fontenc}
\usepackage[utf8]{inputenc}

\usepackage{amsfonts,amsmath,bm,hhline}
\usepackage{epsfig}
\usepackage{color}
\usepackage[hang]{caption2}
\usepackage[normalsize,it,hang]{subfigure}
\newtheorem{remark}{Remark}  
  
\DeclareGraphicsExtensions{.jpg,.png,.jpg,.jpg}

\usepackage{algorithm}
\usepackage{algpseudocode}

\title{{\tt \scriptsize IEEE 14th International Conference on Systems and Control (ICSC'2026), December 16-18, 2026 -- Porto, Portugal} \\ \LARGE \bf Euler-Lagrange-like equations for the optimal control of \\ arbitrary nonlinear systems with equality and inequality constraints: \\
Preliminary results}

\author{ Michel Fliess$^{1,4}$, C\'edric Join$^{2}$,
Pierre-Vincent Koseleff$^{3}$
\thanks{$^{1}$ LJLL (CNRS, UMR 7598), Sorbonne Universit\'{e}, 4 place Jussieu, 75005 Paris, France (e-mail: michel.fliess@sorbonne-universite.fr).}%
\thanks{$^{2}$ CRAN (CNRS, UMR 7039)), Universit\'{e} de Lorraine, BP 239, 54506 Vand{\oe}uvre-l\`{e}s-Nancy, France (e-mail: cedric.join@univ-lorraine.fr)}%
\thanks{$^3$ IMJ-PRG (CNRS, UMR 7586), Sorbonne Universit\'{e}, INRIA-Paris, 4 place Jussieu, 75005 Paris, France (e-mail: pierre-vincent.koseleff@sorbonne-universite.fr) }%
\thanks{$^{4}$ AL.I.E.N., 7 rue Maurice Barr\`{e}s, 54330 V\'{e}zelise, France (e-mail: michel.fliess@alien-sas.com)}%
}

\begin{document}

\maketitle
\thispagestyle{empty}
\pagestyle{empty}

\begin{abstract}
We extend the Euler--Lagrange approach to time-invariant linear quadratic regulation (LQR) and to optimal control of flat nonlinear systems to general nonlinear systems, without assuming flatness. Building on the differential-field framework and the use of K\"{a}hler differentials in the definition of flatness-based control, we adapt the classical Euler--Lagrange proof to dependent variables by leveraging a 1937 algebraic result on modules over non-commutative principal ideal rings. The resulting formalism readily handles equality constraints and incorporates inequality constraints via control barrier functions. We illustrate the approach with numerical experiments on a non-flat single-input nonlinear system: shooting methods are essential, and the results highlight the need to choose sufficiently small barrier-function coefficients. We close by pointing out links with computer algebra and, to enable comparisons with classical optimal control settings, by suggesting the study of mechanical examples and machine-learning-inspired topics.

    
\end{abstract}


\section{Introduction}
The Euler-Lagrange equation, which is the key ingredient of variational calculus (see, {\it e.g.}, \cite{courant,gelfand,bourguignon}), has recently been used \cite{jdf25} for a new look on time-invariant linear quadratic regulators (LQRs) where, thanks to the module-theoretic approach to controllability, elementary linear differential equations with constant coefficients become, instead of the Riccati-type equations, the main tool, both from theoretical and practical viewpoints. Then, the two-point boundary value problem is tractable. This leads to several advances like, for instance, a framework for \emph{model-free predictive control} \cite{mfpc,marrakech} and a better understanding of some aspects of the \emph{turnpike} phenomenon \cite{turnpike}.  In any integral criterion $\int_{0}^T \mathcal{L} dt$, where $T$ is given, the Lagrangian $\mathcal{L}$ may be expressed for such systems as a function of the components of a \emph{flat output} and of their derivatives up to some finite order. The independence of the components of the flat output yields the Euler-Lagrange equation, which therefore remains valid \cite{batna} for nonlinear flat systems \cite{flmr_ijc}. Let’s briefly explain why we cannot in general obtain an Euler-Lagrange equation for a non-flat system. Take for instance a classic state-space description where ${\bf u} = \{u_1, \dots, u_m\}$ and ${\bf x} = \{x_1, \dots, x_n\}$ are respectively the control and the state variables. Assume that the Lagrangian $\mathcal{L}$ is a sufficiently smooth function of $\bf u$ and $\bf x$. The proof relies on the fact that the G\^{a}teaux differential of the functional $\int_{0}^T \mathcal{L} dt$ vanishes.  This slant corresponds to perturb independent system variables, which subsumes the whole system. This independence condition does not hold if the system is not flat. 

This communication outlines an extension of the Euler-Lagrange equations to nonlinear systems that are not necessarily flat—a domain where currently only the Pontryagin Maximum Principle and the Hamilton-Jacobi-Bellman equation apply (see, {\it e.g.}, \cite{trelat,liber}). \emph{Differential algebra} (see, {\it e.g.}, \cite{ritt,kolchin}) provides a convenient mathematical formalism, which has already been employed \cite{flmr_ijc} to introduce flatness-based control. By utilizing the module of K\"{a}hler differentials—also featured in \cite{flmr_ijc,heol}—this framework bypasses the aforementioned non-independence of perturbations by leveraging a purely algebraic result on modules over noncommutative principal ideal rings, tracing back to Jacobson in 1937 \cite{cohn}.\footnote{This property is also useful in mathematical physics (see, {\it e.g.}, \cite{carpentier}).} Our field-theoretic framework encompasses equality constraints in optimal control directly by incorporating them into the system description. Meanwhile, \emph{control barrier functions} (\emph{CBFs}), or \emph{interior penalty methods}, allow inequality constraints to be reformulated as unconstrained problems (see, {\it e.g.}, \cite{petit,grizzle,ames,malisani,cran}),  especially with ``very  small'' multiplicative coefficients. To the best of our knowledge, CBFs are applied here in a novel manner, even if most appealing results with small coefficients were also obtained by Malisani et al. \cite{petit}.

Our presentation is organized as follows. Sect.~\ref{ele} begins with a review of differential algebra and modules over noncommutative rings, which serves to derive the Euler-Lagrange-like equations. Sect.~\ref{illus} provides a numerical illustration. Constraints—including control barrier functions for inequality constraints—are analyzed in Sect.~\ref{const}, while Sect.~\ref{exper} presents several numerical experiments. Potential directions for future work are outlined in Sect.~\ref{conclu}.

\section{Extending the Euler-Lagrange equation}\label{ele}
\subsection{Algebraic preliminaries}\label{prelim}
\subsubsection{Differential fields}
An (\emph{ordinary}) \emph{differential ring} is a commutative ring\footnote{See, {\it e.g.}, \cite{lang} for basics in algebra, and, also, \cite{flmr_ijc,ieee90} for summaries in control journals.} $R$ equipped with a single derivation $\frac{d}{dt}$ such that $\forall a, b \in R$, $\frac{d}{dt}(a + b) = \dot{a} + \dot{b}$, $\frac{d}{dt}(ab) = \dot{a}b + a\dot{b}$. An element $c \in R$ is said to be  \emph{constant} if and only if $\dot{c} = 0$. A \emph{differential ideal} $\frak{I} \subseteq R$ is a differential subring which is also an ideal. An (ordinary) differential ring which is a field is called an (\emph{ordinary}) \emph{differential field}. All fields are assumed to be of characteristic $0$. A differential field \emph{extension} $L/K$ is defined by two differential fields $K$, $L$, $K \subseteq L$, such that the derivation on $K$ is the restriction on $K$ of the derivation of $L$. \\
{\bf Notation}: Write $K\langle {\bf s} \rangle \subseteq L$ the differential field generated by $K$ and ${\bf s} \subset L$. \\
The extension $L/K$ is said to be \emph{differentially algebraic} if and only if any element in $L$ satisfies an algebraic differential equation with coefficient in $K$. An extension $L/K$, which is not differentially algebraic, is said to be \emph{differentially transcendental}. Elements $\xi_1, \dots, \xi_\kappa \in L$ are said to be \emph{differentially $K$-algebraically independent} if and only if they are with their derivatives of any order $K$-algebraically independent.
Such an independent set, which is maximal with respect to inclusion, is called a \emph{differential transcendence basis} of the $L/K$. Two such bases have the same cardinality, which is called the \emph{differential transcendence degree} of $L/K$, and written diff tr d° $L/K$. The differential field extension $L/K$ is said to be \emph{purely differentially transcendental} if, and only if, it is generated by a differential transcendence basis. The two following properties are equivalent
\begin{itemize}
    \item diff tr d° $L/K$ $=0$; 
    \item the familiar, \textit{i.e.}, non-differential, transcendence degree of $L/K$ is finite.
\end{itemize} 
The ring of linear differential operators $K[\frac{d}{dt}] = \sum_{\rm finite} a_\lambda \frac{d^\alpha}{dt^\alpha}$, $a_\lambda \in K$, which is commutative if and only if $K$ is a field of constants, is a left and right principal ideal domain \cite{cohn}.

\subsubsection{K\"{a}hler differentials}\label{ka} They were introduced in commutative algebra to mimic some features of differential calculus (see, \textit{e.g.}, \cite{kunz}). They have been extended to differential algebra \cite{johnson}. Consider a finitely generated differential field extension $L/K$. Introduce the (K\"ahler) differential ${\rm d}_{L/K}: L \rightarrow \Omega_{L/K}$ where $\Omega_{L/K}$ is a finitely generated left $L[\frac{d}{dt}]$-module, such that $\forall a \in L$,  ${\rm d}_{L/K} a \in \Omega_{L/K}$ should intuitively be viewed as a ``small variation'' of $a$:
\begin{itemize}
\item $\forall a \in L$, ${\rm d}_{L/K} \dot{a} = \frac{d}{dt}{\rm d}_{L/K} a$; 

\item  $\forall a, b \in L$, ${\rm d}_{L/K} (a + b) = {\rm d}_{L/K} a + {\rm d}_{L/K} b$ and ${\rm d}_{L/K} (ab) = a {\rm d}_{L/K} b + b {\rm d}_{L/K} a$;

\item $\forall c \in K$, ${\rm d}_{L/K} c = 0$.
\end{itemize}
The \emph{rank} of the module $\Omega_{L/K}$ is equal to $\text{diff tr d°} L/K$. Note that $L[\frac{d}{dt}]$ is a noncommutative principal ideal ring \cite{cohn}. It follows that $\Omega_{L/K}$ is free when it is torsion-free and possess a basis, of cardinality equal to its rank \cite{cohn}

\subsubsection{Control systems}\label{contr}
A \emph{control system} is a finitely generated differential field extension $\mathcal{D}/k$, that is assumed to be differentially transcendental. 
Introduce a finite set of \emph{output variables} ${\bf y} = \{y_1, \dots, y_p \} \subset \mathcal{D}$. 
The system $\mathcal{D}/k$ is said to be \emph{(differentially)} \emph{flat} if, and only if, the algebraic closure of $\mathcal{D}$ is $k$-isomorphic to the algebraic closure of a purely differentially transcendental extension $\mathfrak{T}/k$. The components of $Y$ are called \emph{flat}, or \emph{linearizing}, outputs if and only if it is possible to choose $\mathfrak{T} = k \langle {\bf y} \rangle$.

\subsubsection{Variational systems}\label{tgt} The left $\mathcal{D}[\frac{d}{dt}]$-module $\Omega_{\mathcal{D}/k}$ is the \emph{variational} linear system associated to $\mathcal{D}/k$. Remember \cite{flmr_ijc,scl} that $\Omega_{\mathcal{D}/k}$ is \emph{controllable} if and only if $\Omega_{\mathcal{D}/k}$ is a free module. Results in \cite{sontag1,sontag2,coron} should be interpreted as showing that this property is the analogue in our language of the celebrated \emph{strong accessibility} property, due to Sussmann and Jurdjevic \cite{suss}, of nonlinear control systems in the differential geometric setting via Lie brackets of vector fields (see, {\it e.g.} \cite{isidori}). A control system $\mathcal{D}/k$ such that its variational system $\Omega_{\mathcal{D}/k}$ is controllable will therefore be called \emph{strongly accessible}. This property is assumed to hold in the sequel.

\subsection{Some calculus of variations}
\subsubsection{Generalities}
The \emph{criterion} $J$ belongs to a differential overfield $\mathcal{E}$ of $\mathcal{D}$, such that its derivative $\frac{dJ}{dt} = \mathcal{L}$, which is called the \emph{Lagrangian}, belongs to $\mathcal{D}$. Thus $d_{\mathcal{E}/k}J \in \Omega_{\mathcal{E}/k}$, and $\frac{d}{dt}(d_{\mathcal{E}/k}J) = d_{\mathcal{D}/k}\mathcal{L}$.

Let $\varpi = \{\varpi_\iota \mid  \iota \in I \} \subset \Omega_{\mathcal{D}/k}$, ${\rm card} (I) = \text{diff tr d°} \mathcal{D}/k$, be a basis of $\Omega_{\mathcal{D}/k}$. Then
\begin{equation*}\label{basis}
d_{\mathcal{D}/k}\mathcal{L} = \sum_{\iota \in I} \mathfrak{c}_\iota \varpi_\iota,  \quad \mathfrak{c}_\iota  \in \mathcal{D}[\frac{d}{dt}]
\end{equation*}
\subsubsection{An elementary detour via classic analysis}\label{detour}
Assume that all functions we are dealing with are "sufficiently smooth." With respect to more usual notations, set
$J = \int_{0}^{T} \mathcal{L} d\sigma$, where $T > 0$ is a given constant. Introduce $\int_{0}^T c_{\iota, \gamma} \varpi^{(\gamma)}_{\iota} d\sigma$, $c_{\iota, \gamma} \in \mathcal{D}$, $\gamma \geq 1$, where $\varpi_\iota$ is a "perturbation." Integration by part yields
$$\int_{0}^T c_{\iota, \gamma_\iota} \varpi_{\iota}^{(\gamma_{\iota})} d\sigma = [c_{\iota,\gamma_{\iota}} \varpi_{\iota}^{(\gamma_{\iota} - 1)}]_{0}^T - \frac{dc_{\iota, \gamma_{\iota}}}{d\sigma}\varpi_{\iota}^{(\gamma_{\iota} - 1)}$$
Suitable boundary conditions on $\varpi_\iota$ and its derivatives imply, $\forall \iota, \gamma$, $[c_{\iota, \gamma_{\iota}} \varpi_{\iota}^{(\gamma_{\iota} - 1)}]_{0}^T = 0$. By induction we get $\int_{0}^T \mathbf{c}_\iota  \varpi_{\iota} d\sigma$, $\mathbf{c}_\iota \in \mathcal{D}$, which, when regarded as a G\^{a}teaux derivative, should be equal to $0$ in order to obtain a stationary point. It yields, since $\varpi_{\iota}$ is "almost" arbitrary, $\mathbf{c}_\iota = 0$. 

\subsubsection{Euler-Lagrange-like differential fields}\label{el}

The calculations of Sect. \ref{detour} show that $\mathbf{c}_\iota \in \mathcal{D}$, $\iota \in I$. They define in a suitable differential subring $\mathfrak{A} \subset \mathcal{D}$, the quotient field of which is $\mathcal{D}$, a differential ideal $\mathfrak{I}$ which is assumed to be prime. Let $\mathfrak{K}$ be the quotient differential field of $\mathfrak{A}/\mathfrak{I}$. The canonical \emph{differential specialization} \cite{kolchin} $\mathfrak{A} \rightarrow \mathfrak{K}$ can be extended to a \emph{differential place} \cite{place} $\mathcal{D} \rightarrow \mathfrak{K}$, {\it i.e.}, a differential field homomorphism which is not everywhere defined. The differential field $\mathfrak{K}$, which subsumes the optimization problem, is called the \emph{Euler-Lagrange-like}, or the \emph{fundamental}, differential field\footnote{We also say \emph{Euler-Lagrange-like equations}, with a slight abuse of terminology.} corresponding to the optimal control problem (OPC). Assume that 
\begin{itemize}
    \item $\mathfrak{K}$ contains a non-constant element,
    \item the extension $\mathfrak{K}/k$ is differentially algebraic and, therefore, tr d° $\mathfrak{K}/k$ is finite. 
\end{itemize}
Then the corresponding OPC is said to \emph{complete}. A remarkable recent result due to Pogudin \cite{pogudin} states the existence of a \emph{differential primitive element} for the extension $\mathfrak{K}/k$, {\it i.e.}, an element $p \in \mathfrak{K}$ such that $\mathfrak{K} = k \langle p \rangle$. It proves, perhaps for the first time, that the Euler-Lagrange-like equation may be summarized by a single differential equation.
\begin{remark}
If the system is flat, the best solution might be to use the flat output \cite{batna}. If it is not flat, why not using, as below, $\mathbf{c}_\iota = 0$, $\iota \in I$, in conjunction with the system equation?
\end{remark}

\subsection{A few numerical illustrations}\label{illus}
\subsubsection{Algebraic preliminaries}
According to \cite{isidori}, the strongly accessible monovariable dynamics 
\begin{equation}\label{isido}
\begin{cases}
\dot x_1=x_2\\
\dot x_2=x_3\\
\dot x_3=u\\
\dot x_4=x_1+x_3^2
\end{cases}
\end{equation}
is not linearizable via a static state feedback. It is not flat since it is also not linearizable by a dynamic feedback \cite{charlet}. Replace for simplicity's sake the the notation $d_{\mathbb{R}\langle x_1, \dots, x_4, u \rangle / \mathbb{R}}$ for K\"{a}hler differential by $d$. The corresponding variational system reads
 \begin{equation*}
\begin{cases}
d\dot x_1=dx_2\\
d\dot  x_2=dx_3\\
 d\dot x_3=du\\
d\dot x_4=dx_1+2x_3dx_3\\
\end{cases}
\end{equation*}
is, according to Sects. \ref{ka} and \ref{tgt}, a free left-module of rank $1$, over $\mathbb{R}\langle x_1, \dots, x_4, u \rangle [\frac{d}{dt}]$. Using the Hermite method \cite{GK2013}, the differential form $$\varpi=2\dot x_3dx_1-2x_3dx_2+dx_4$$ is a basis of this free module of rank $1$.
\subsubsection{Two Lagrangians}
Associate to Eq. \eqref{isido}, two minimizing OPCs 
$$J_\alpha = \int_{0}^{T} L_\alpha dt, \quad \alpha = 0, 1$$
where $L_\alpha \in \mathbb{R}\langle x_1, \dots, x_3, u \rangle$.
Sects \ref{detour} and \ref{el} yield via lengthy calculations which cannot be reproduced in this short research announcement the following Euler-Lagrange-like equation (bearing in mind that $\ddot x_3 = \dot u$):
\begin{equation}\label{La}
\frac{d}{dt}\left( 
\frac{\frac{\partial L_{\alpha} }{\partial x_1} - 
\frac{d}{dt} \frac{\partial L_{\alpha} }{\partial x_2} +
\frac{d^2}{dt^2} \frac{\partial L_{\alpha} }{\partial x_3} -
\frac{d^3}{dt^3} \frac{\partial L_{\alpha} }{\partial u}}{1+2 \ddot x_3} \right ) = 0
\end{equation}
\begin{enumerate}
    \item 
    Set $L_1 = x_{1}^{2} + x_{2}^{2}$. Eq. \eqref{La} becomes 
    \begin{equation*}
    \frac{d}{dt}\left(\frac{x_1 - x_3}{1+2\ddot x_3}\right)=0.
    \end{equation*}
\item With $L_2 = x_{1}^{2} + u^{2}$, we obtain
\begin{equation}\label{L2}
\frac{d}{dt} \left ( \frac{x_1 - u^{(3)}}{1+2 \ddot x_3} \right ) = 
\frac{d}{dt} \left ( \frac{x_1 - x_3^{(4)}}{1+2 \ddot x_3} \right ) = 
0 .
\end{equation}

\end{enumerate}
\subsubsection{Computer experiments}\label{exp}
\begin{figure*}[!ht]
\centering
\subfigure[\footnotesize $x_1$]
{\epsfig{figure=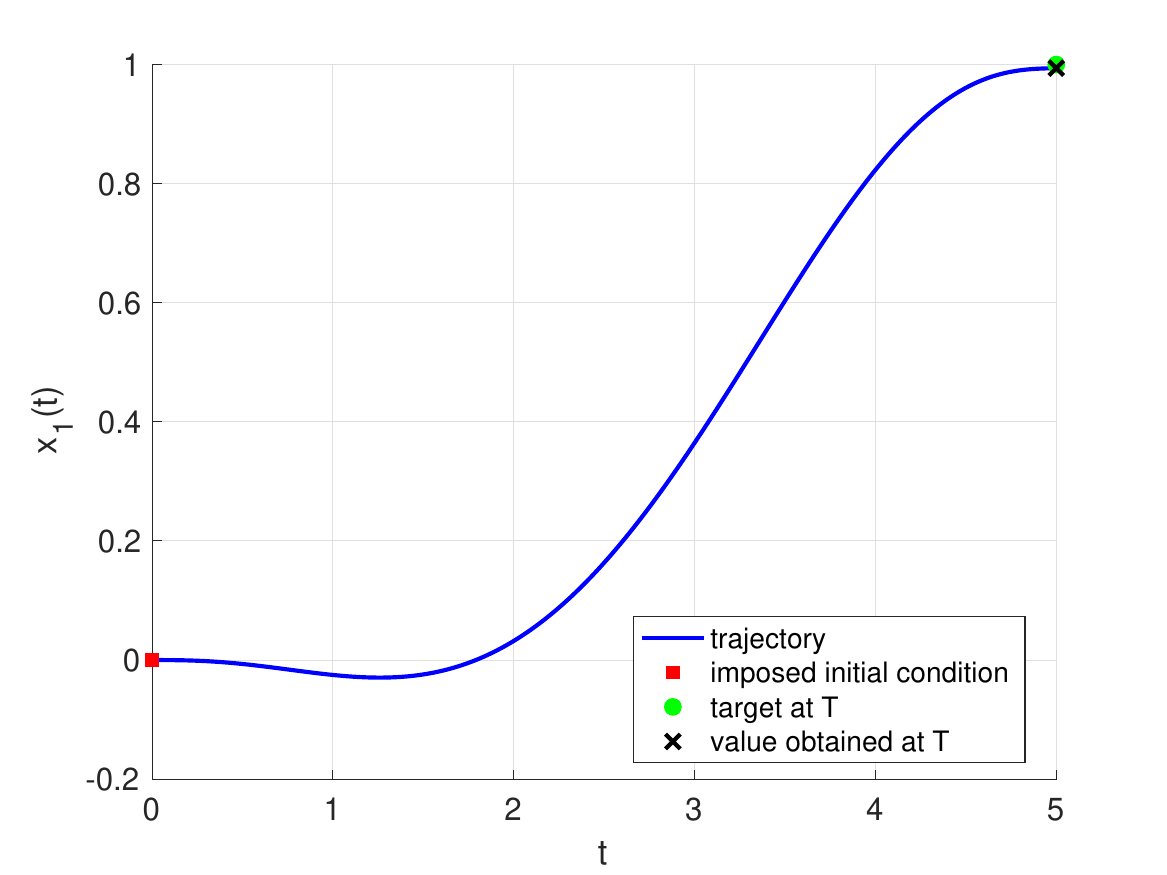,width=0.22\textwidth}}
\subfigure[\footnotesize $x_2$]
{\epsfig{figure=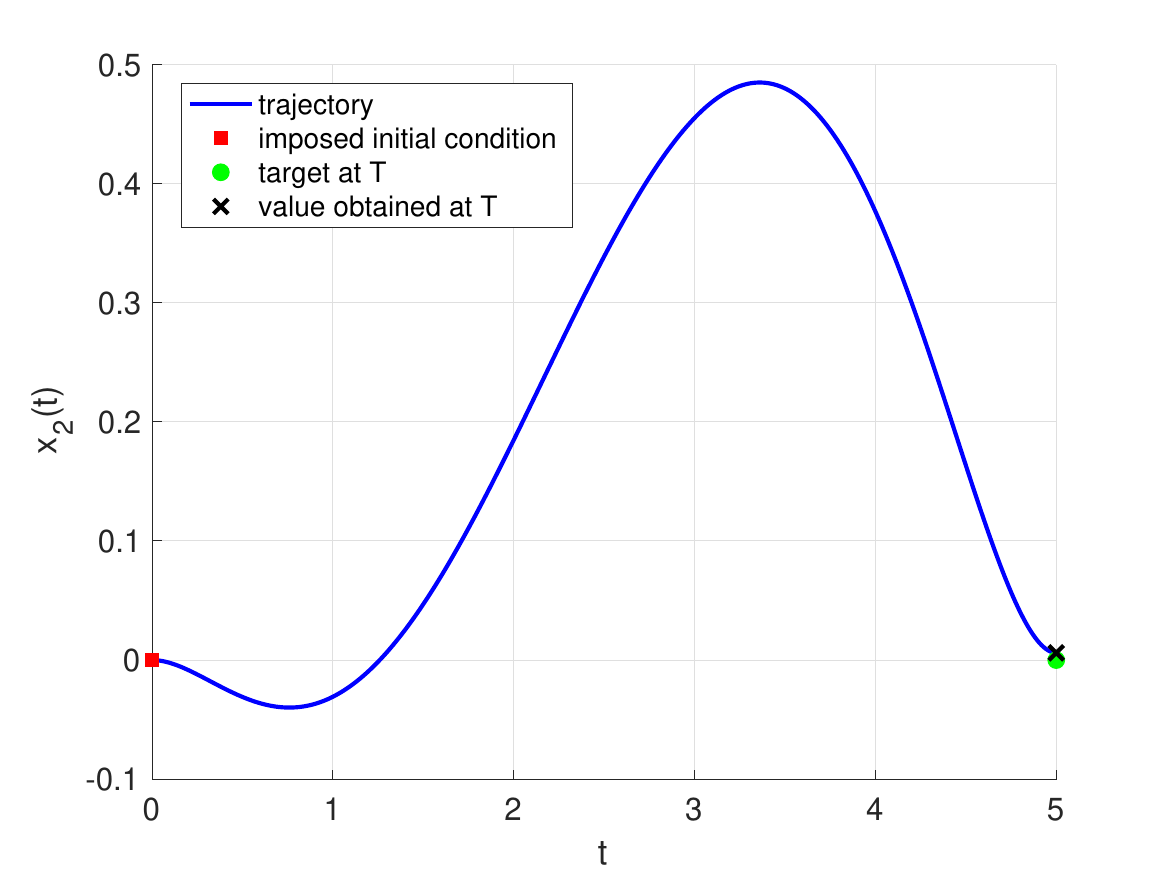,width=0.22\textwidth}}
\subfigure[\footnotesize $x_3$ ]
{\epsfig{figure=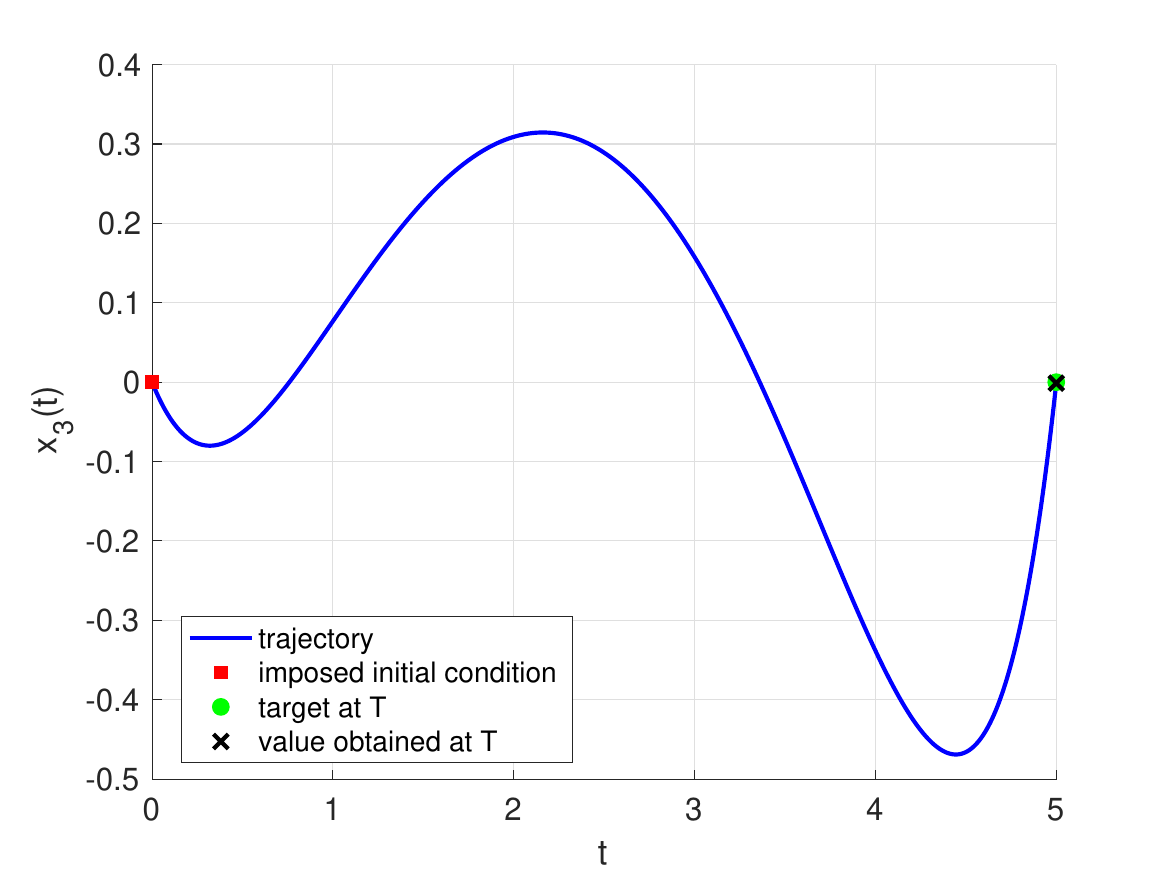,width=0.22\textwidth}}
\subfigure[\footnotesize $x_4$]
{\epsfig{figure=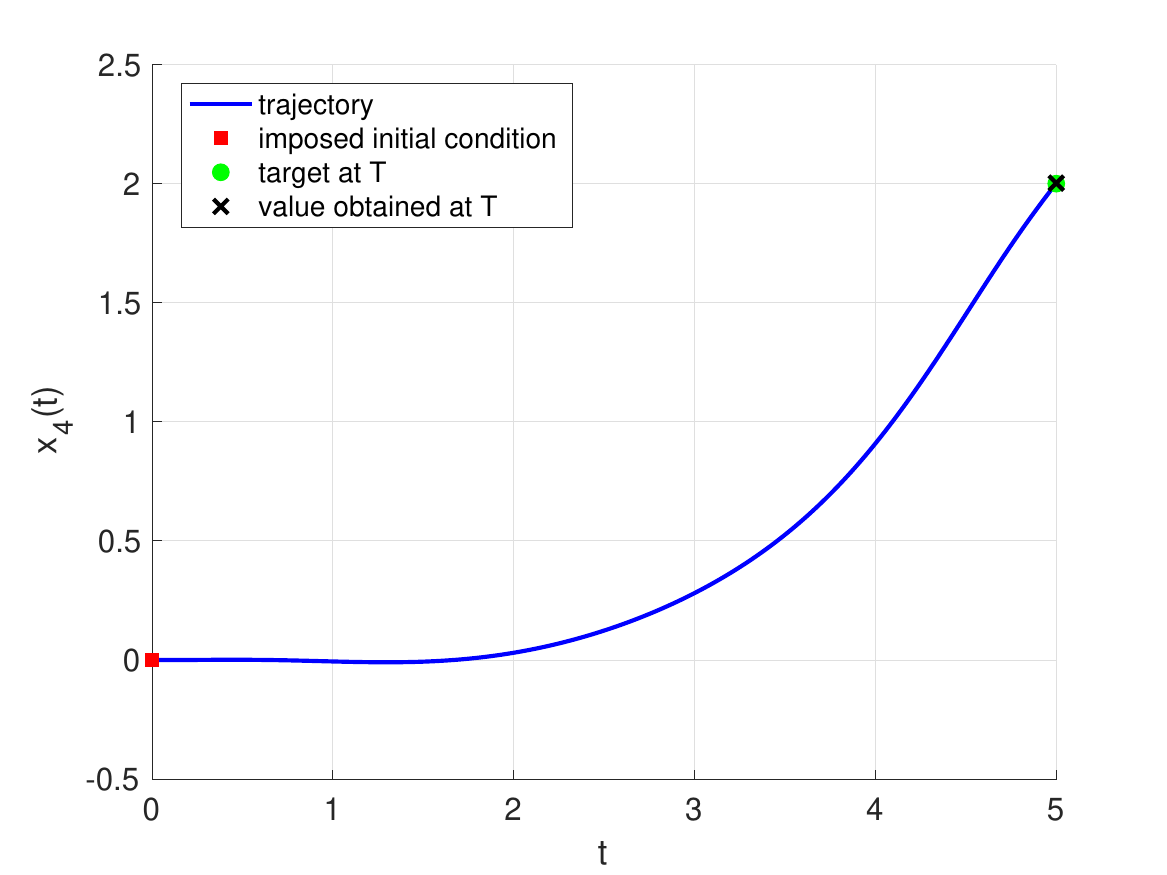,width=0.22\textwidth}}
\caption{Scenario 1: optimal trajectories for states}\label{S1X}
\end{figure*}

\begin{figure*}[!ht]
\centering
\subfigure[\footnotesize $x_1$]
{\epsfig{figure=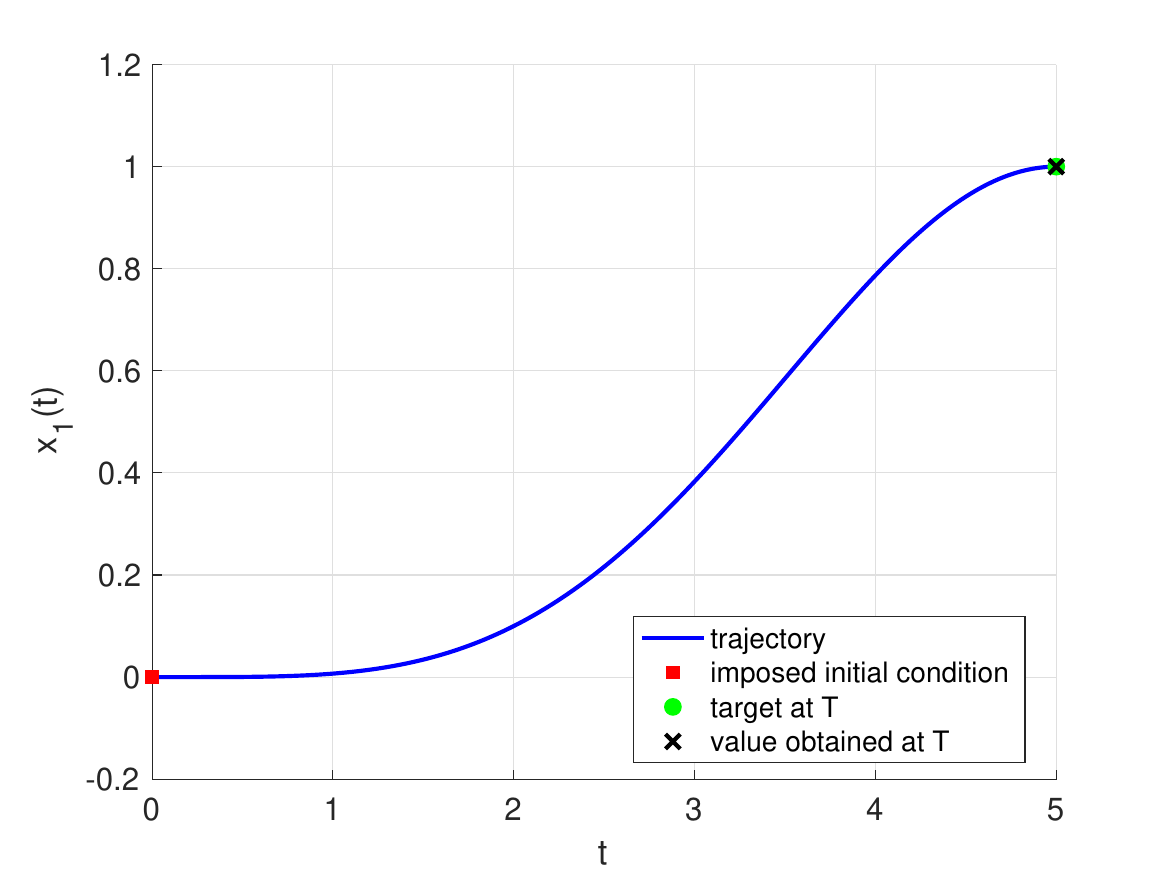,width=0.22\textwidth}}
\subfigure[\footnotesize $x_2$]
{\epsfig{figure=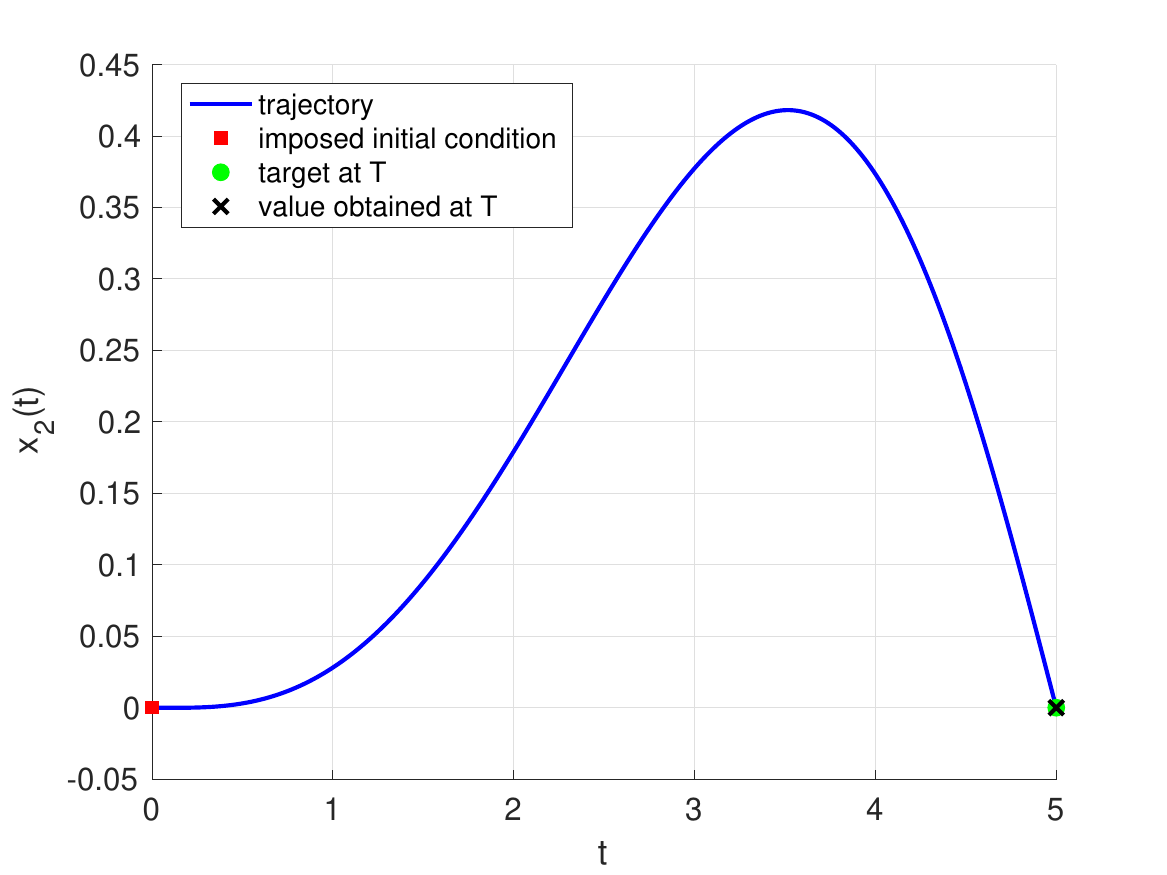,width=0.22\textwidth}}
\subfigure[\footnotesize $x_3$ ]
{\epsfig{figure=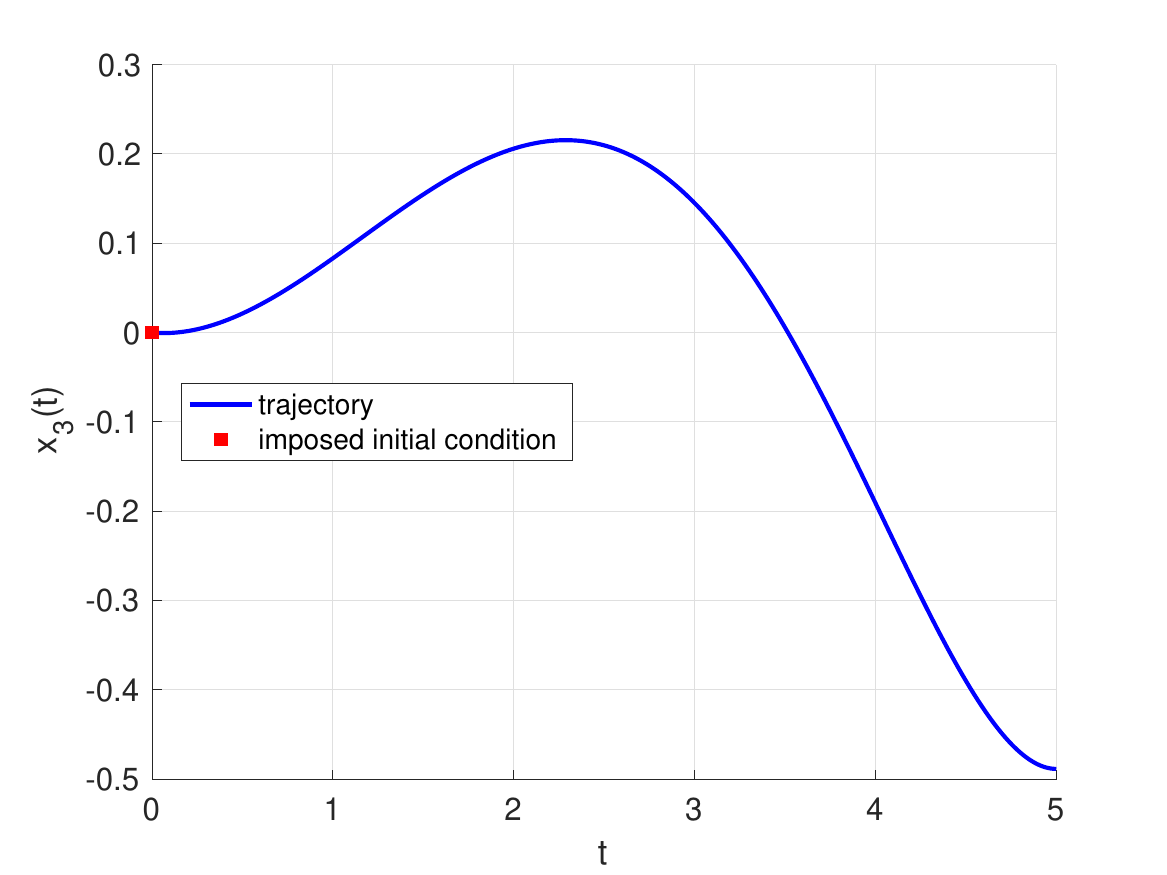,width=0.22\textwidth}}
\subfigure[\footnotesize $x_4$]
{\epsfig{figure=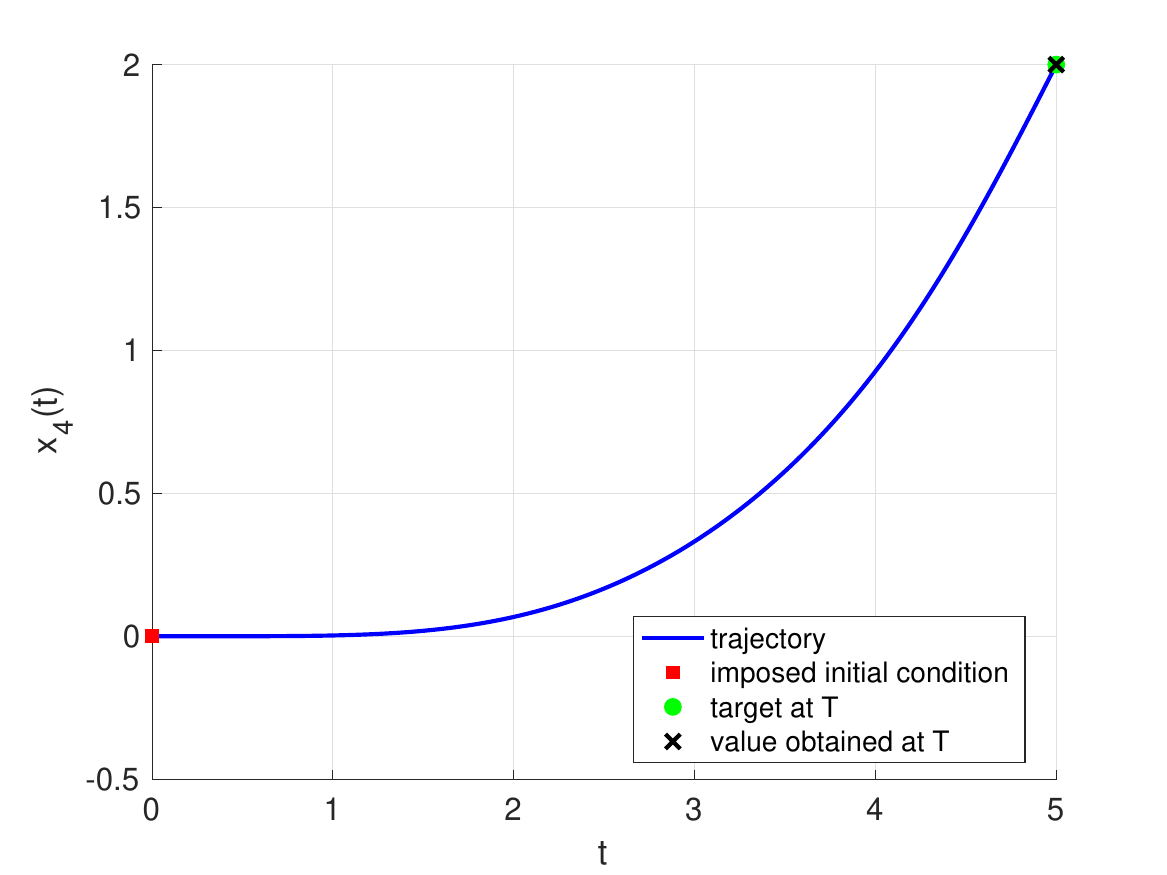,width=0.22\textwidth}}
\caption{Scenario 2: optimal trajectories for state}\label{S2X}
\end{figure*}

\begin{figure*}[!ht]
\centering
\subfigure[\footnotesize Scenario 1]
{\epsfig{figure=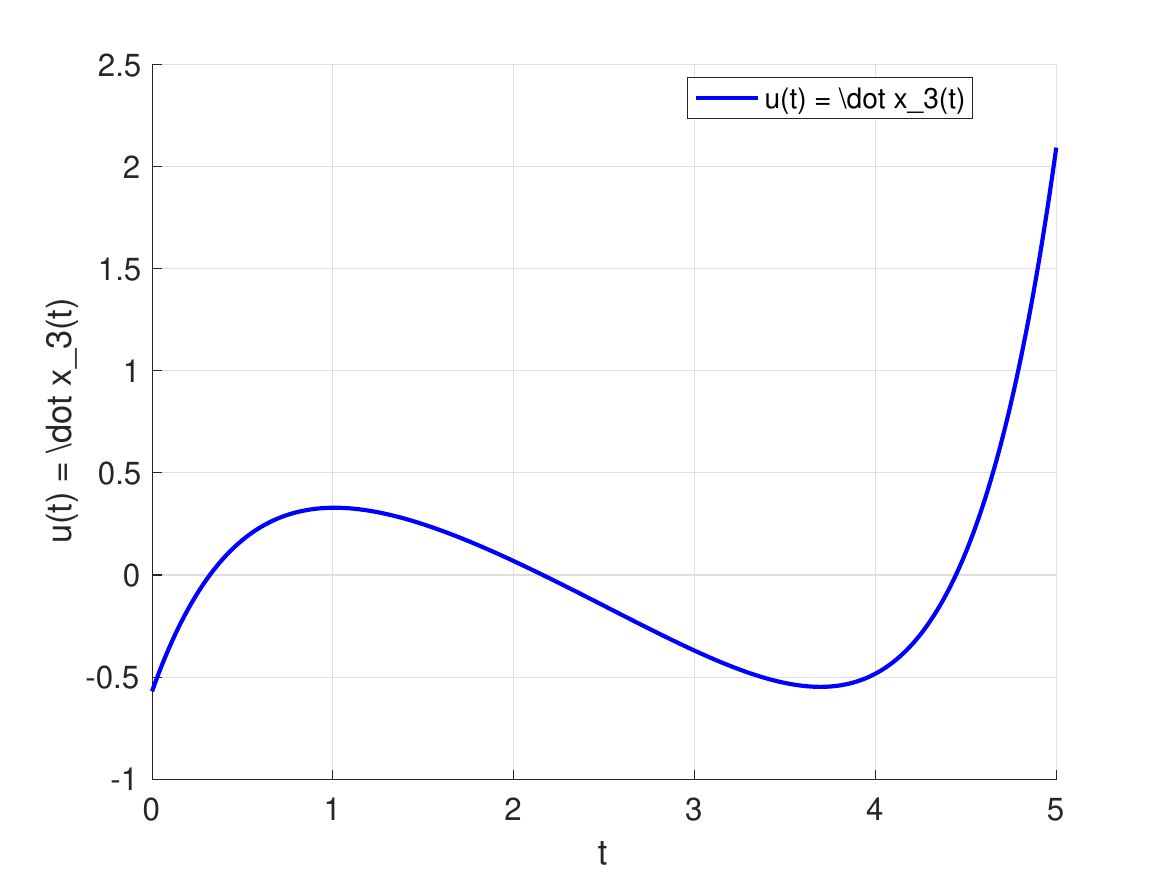,width=0.33\textwidth}}
\subfigure[\footnotesize Scenario 2]
{\epsfig{figure=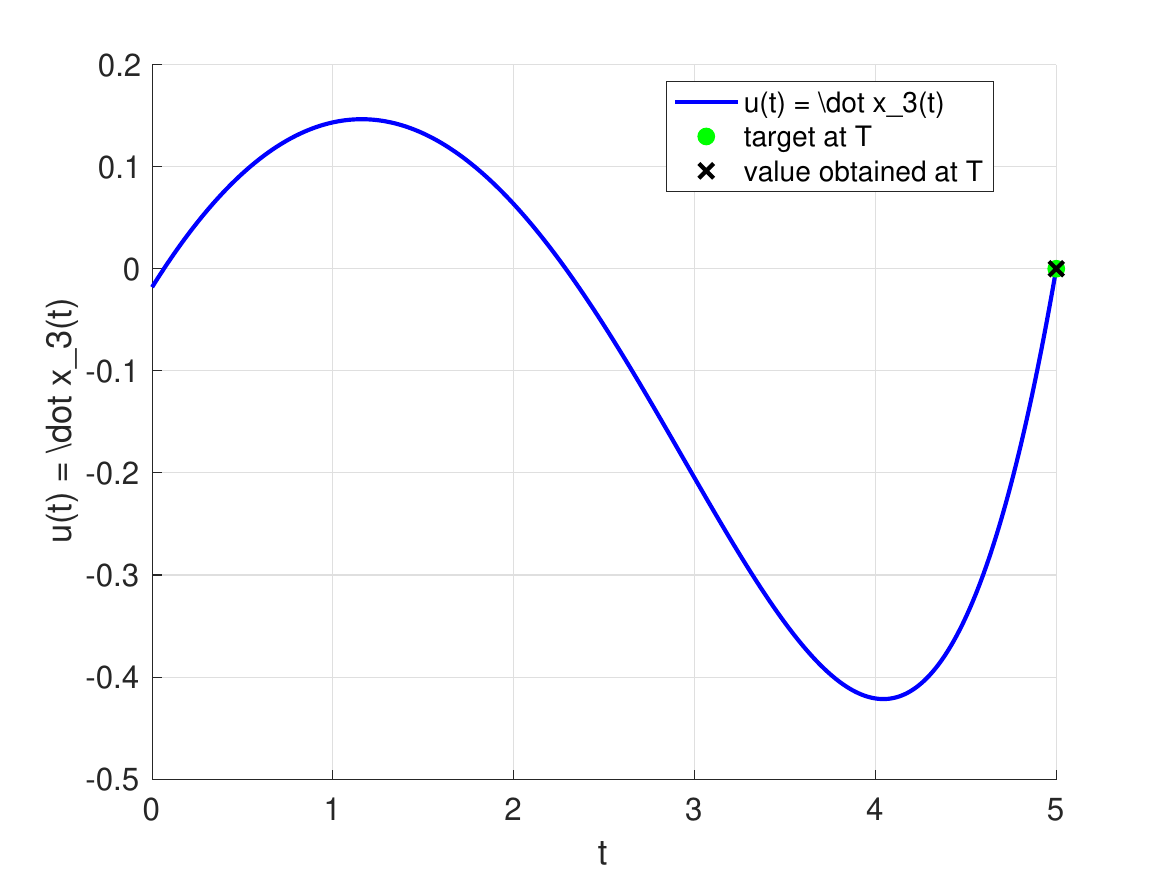,width=0.33\textwidth}}
\caption{Trajectory for input control}\label{SU12}
\end{figure*}

Apply the \emph{shooting method} (see, {\it e.g.}, \cite{trelat,freiburg}) to Eq. \eqref{L2} for two scenarios:
\begin{enumerate}
    \item Initial state $(0, 0, 0, 0)$ at time $t=0$. Final state $(1, 0, 0, 2)$ at time $T = 5$.
    \item Initial state $(0, 0, 0, 0)$ at time $t=0$. Final state $x_1(T) = 1$, $x_2(T) = 0$, $\dot{x}_3(T) = 0$, $x_4(T) = 2$ at $T = 5$. Note that $\dot{x}_3(T) = 0$ is equivalent to $u(T) = 0$.
\end{enumerate}
See Figs. \ref{S1X} and  \ref{SU12}-(a) (resp. \ref{S2X} and \ref{SU12}-(b))
for scenario 1 (resp. 2).

\section{Constraints}\label{const}
\subsection{Equalities}\label{equal}
Consider a finite set of equalities $\mathrm{C}_{\nu, \rm equal} = 0$, $\mathrm{C}_{\nu, \rm equal} \in \mathcal{D}$, $\nu \in I^\prime$, where $I^\prime$ is finite. Like in Sect. \ref{el}, introduce a differential subring of $\mathfrak{C}$, $\mathrm{C}_{\nu, \rm equal} \in \mathfrak{C}$, such that its quotient field is $\mathcal{D}$. The differential ideal $\mathfrak{I}$ generated by $\mathrm{C}_{\nu, \rm equal}$ is assumed to be prime. Write $\mathcal{E}$ the quotient field of $\mathcal{D} / \mathfrak{I}$. Replace system $\mathcal{D}/k$ by $\mathcal{E}/k$. Assume that diff tr d° $\mathcal{E}/k$ $\geq 1$. In plain words it means that we still have some freedom to choose the values of the control variables. Assume moreover that the system $\mathcal{E}/k$  is again strongly accessible. Then its generalized Euler-Lagrange differential field corresponds to the equations satisfied by the optimal trajectories.
\begin{remark}
The following modification of Eq. \eqref{isido}
\begin{equation}\label{isid}
\begin{cases}
\dot x_1=x_2\\
\dot x_2=x_3\\
\dot x_3=u\\
\dot x_4=x_1+x_3^2 + v
\end{cases}
\end{equation}
where $v$ is a new control variable is obviously flat: $x_1$ and $x_4$ are flat outputs. The equality constraint $v = 0$ gives Eq. \eqref{isido} back. It follows that a flat system, which must satisfy some equality constraints, might loose its flatness.
This obvious remark might be useful for the optimal control of flat systems.
\end{remark}

\subsection{Inequalities}\label{ineq}
\subsubsection{Generalities}
Assume that the ground field $k$ is $\mathbb{R}$. Consider a finite set of inequalities $\mathrm{C}_{\mu, \rm inequal} \geq 0$, $\mathrm{C}_{\mu, \rm inequal} \in \mathcal{D}$, $\mu \in I^{\prime \prime}$, where  $I^{\prime \prime}$ is finite. Our \emph{control barrier function} viewpoint consists in modifying the Lagrangian $\mathcal{L}$ via, for instance, 
\begin{equation}\label{modif}
    \mathcal{L}^{\prime \prime} = \mathcal{L} + \sum_{\mu \in I^{\prime \prime}} \frac{\alpha_\mu}{(\mathrm{C}_{\mu, \rm inequal})^{\beta_\mu }}, \quad \alpha_\mu, \beta_\mu > 0 
\end{equation}
\subsubsection{Small coefficients}\label{small}
When $\alpha_\mu$ is ``very small,''
$\mathcal{L}^{\prime \prime} - \mathcal{L}$ is ``very small'' when $\mathrm{C}_{\mu, \rm inequal}$ is not ``too close'' to $0$.\footnote{Those considerations may be made precise via \emph{nonstandard analysis}, which has already been exploited in variational calculus and optimal control (see, {\it e.g.}, \cite{nsa}).} Bellman's principle of optimality permits to state then an optimal solution corresponding to Eq. \eqref{modif} is ``very close'' to an optimal solution except on a ``small'' time interval.



\subsection{Computer experiments}\label{exper}
Assume that $u(t) \geq 0$, $\forall t$, in Eq. \eqref{isido}. Choose $\frac{1}{u^2}$ as control barrier function and replace $L_2$ by $L_3 = x_{1}^{2} + u^{2}+\frac{1}{u^2}$. 
The Euler-Lagrange-like equation becomes, using \eqref{isid}: 
\begin{equation}\label{barrier}
\frac{d}{dt} \left ( \frac{
x_1 - \frac{d^3}{dt^3} (u - u^{-3})}{1+ \ddot x_3}
\right ) = 0 
\end{equation}
or equivalently, in terms of the state variables: 
\begin{equation}\label{barrier-state}
\frac{d}{dt} \left (
\frac{x_1-x_3^{(4)}+\frac{d^3}{d t^3}\big((\dot x_3)^{-3}\big)}
{1+2 \ddot x_3} \right ) = 0.
\end{equation}

\begin{figure*}[!ht]
\centering
\subfigure[\footnotesize $x_1$]
{\epsfig{figure=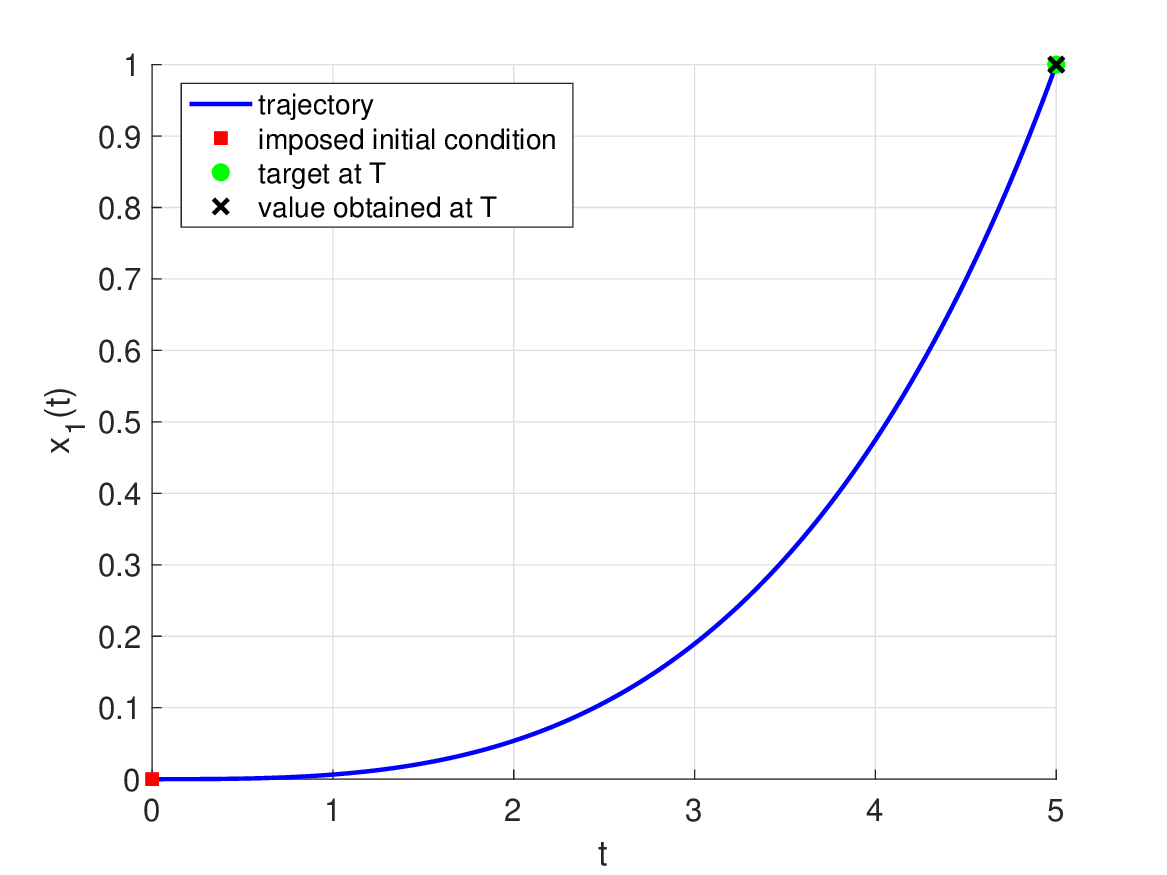,width=0.22\textwidth}}
\subfigure[\footnotesize $x_2$]
{\epsfig{figure=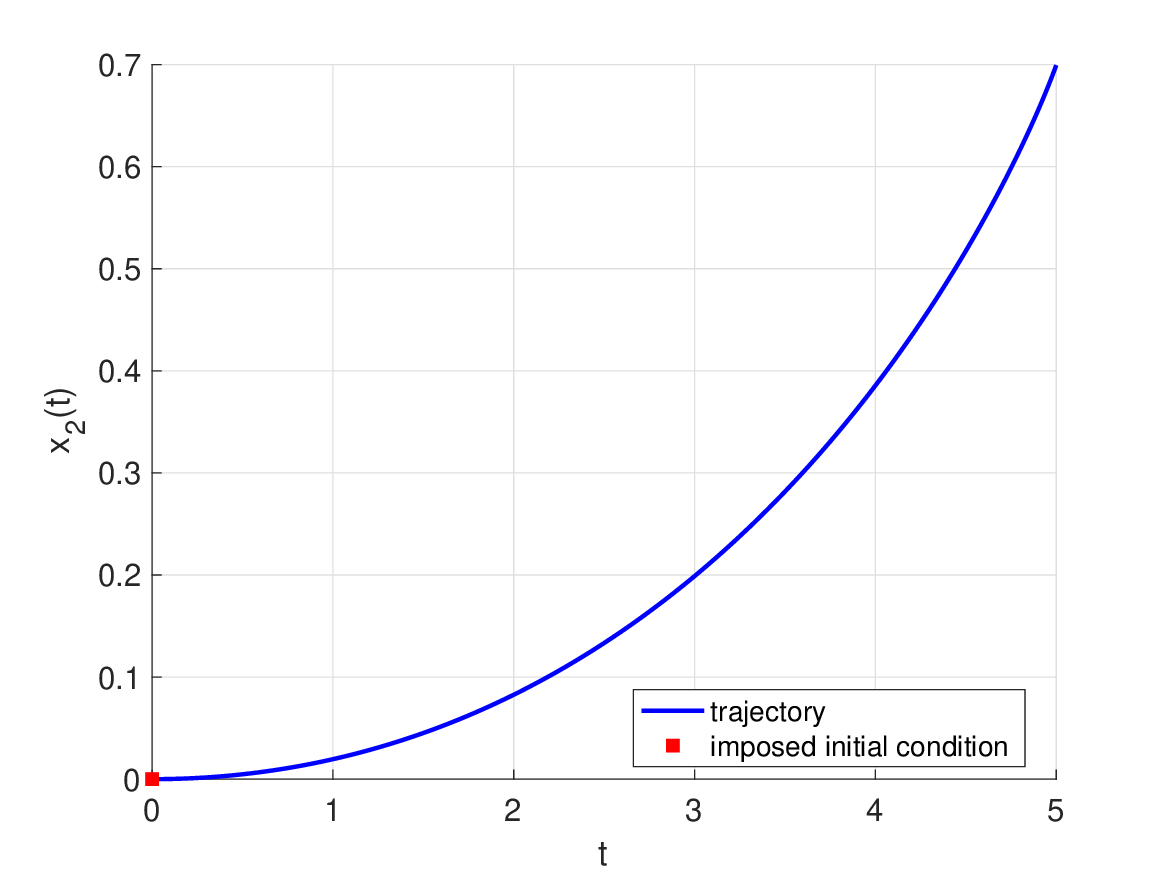,width=0.22\textwidth}}
\subfigure[\footnotesize $x_3$]
{\epsfig{figure=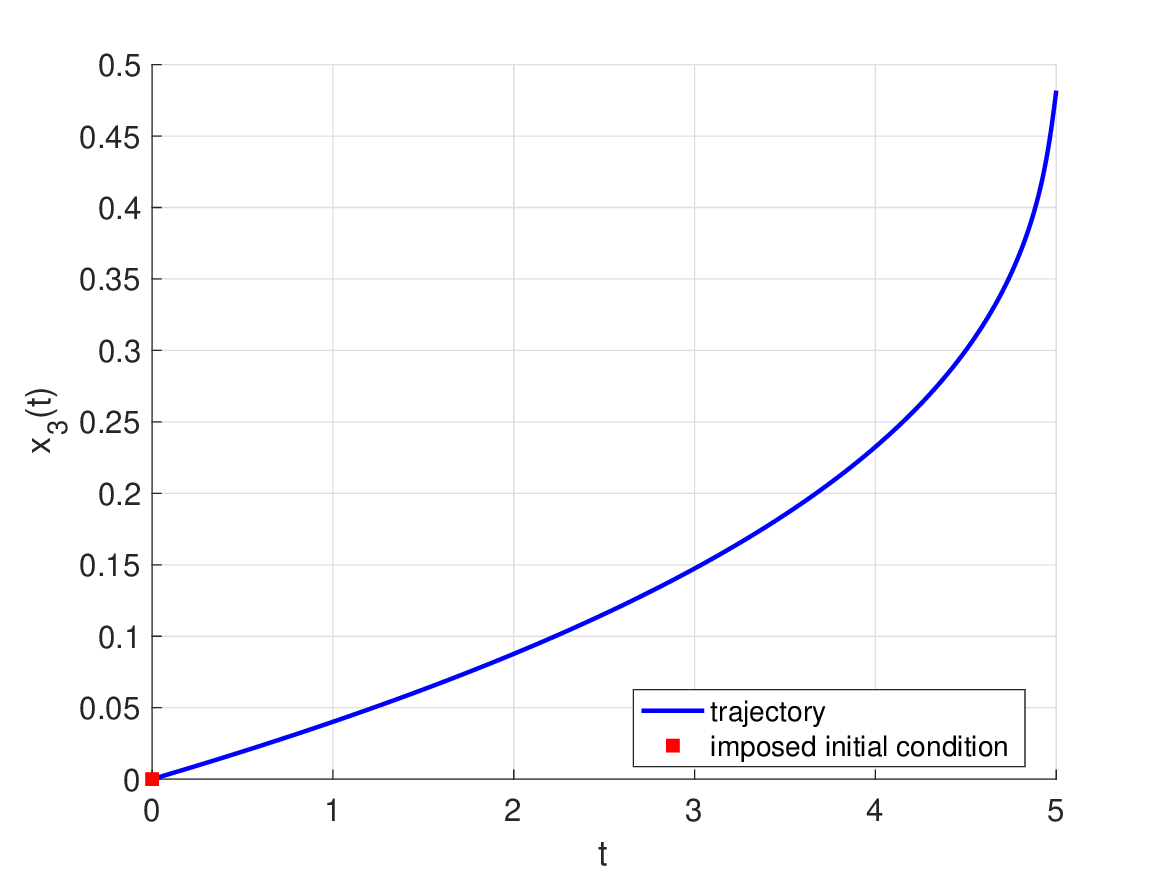,width=0.22\textwidth}}
\subfigure[\footnotesize $x_14$]
{\epsfig{figure=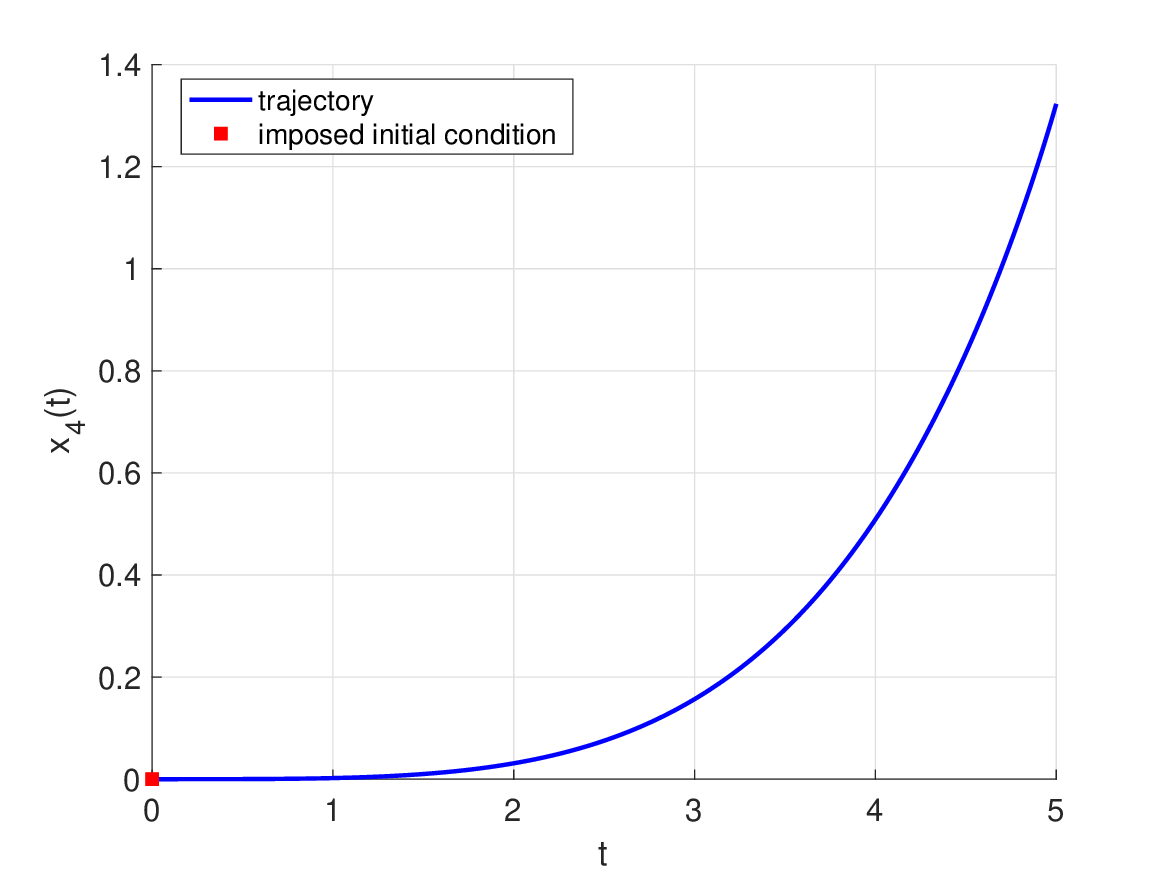,width=0.22\textwidth}}
\caption{Scenario 3: optimal trajectories for state}\label{S3X}
\end{figure*}

\begin{figure*}[!ht]
\centering
\subfigure[\footnotesize Scenario 3]
{\epsfig{figure=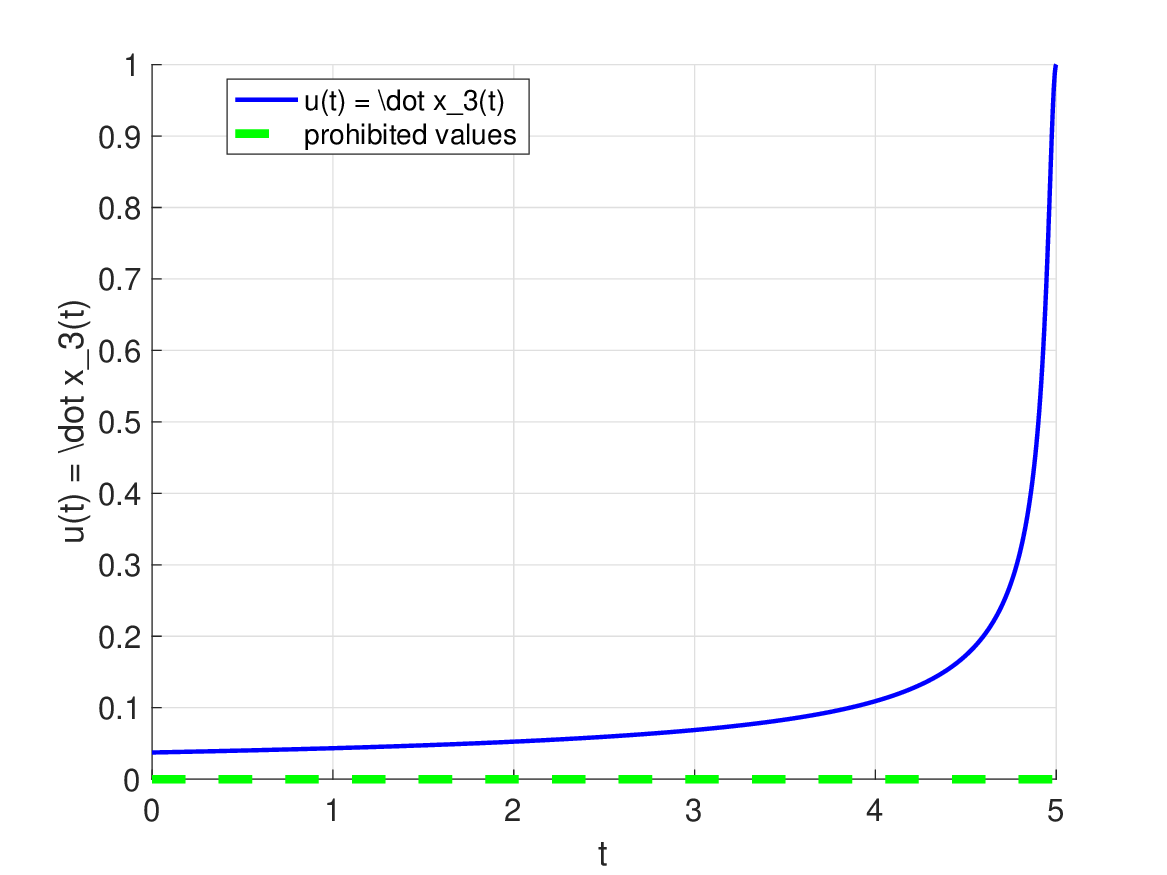,width=0.33\textwidth}}
\subfigure[\footnotesize Scenario 4]
{\epsfig{figure=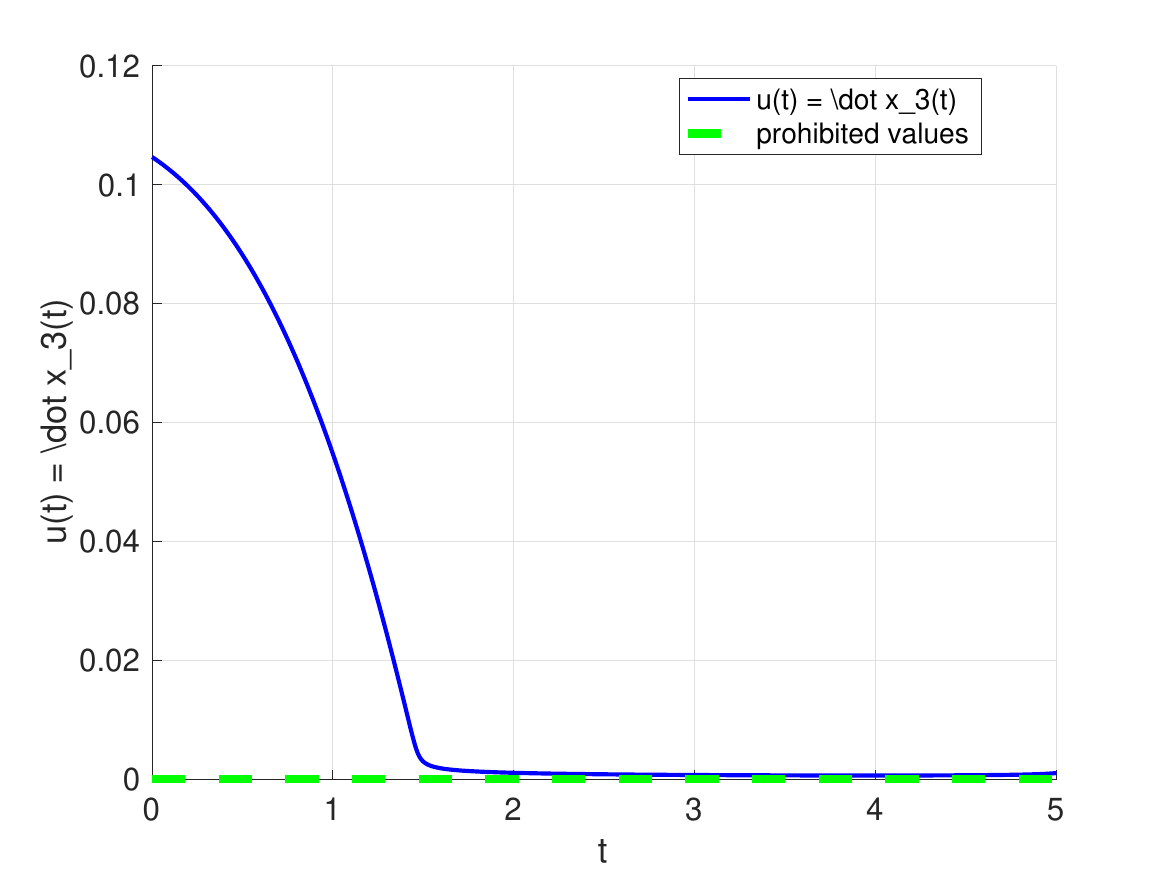,width=0.33\textwidth}}
%
\\
\subfigure[\footnotesize Scenario 5]
{\epsfig{figure=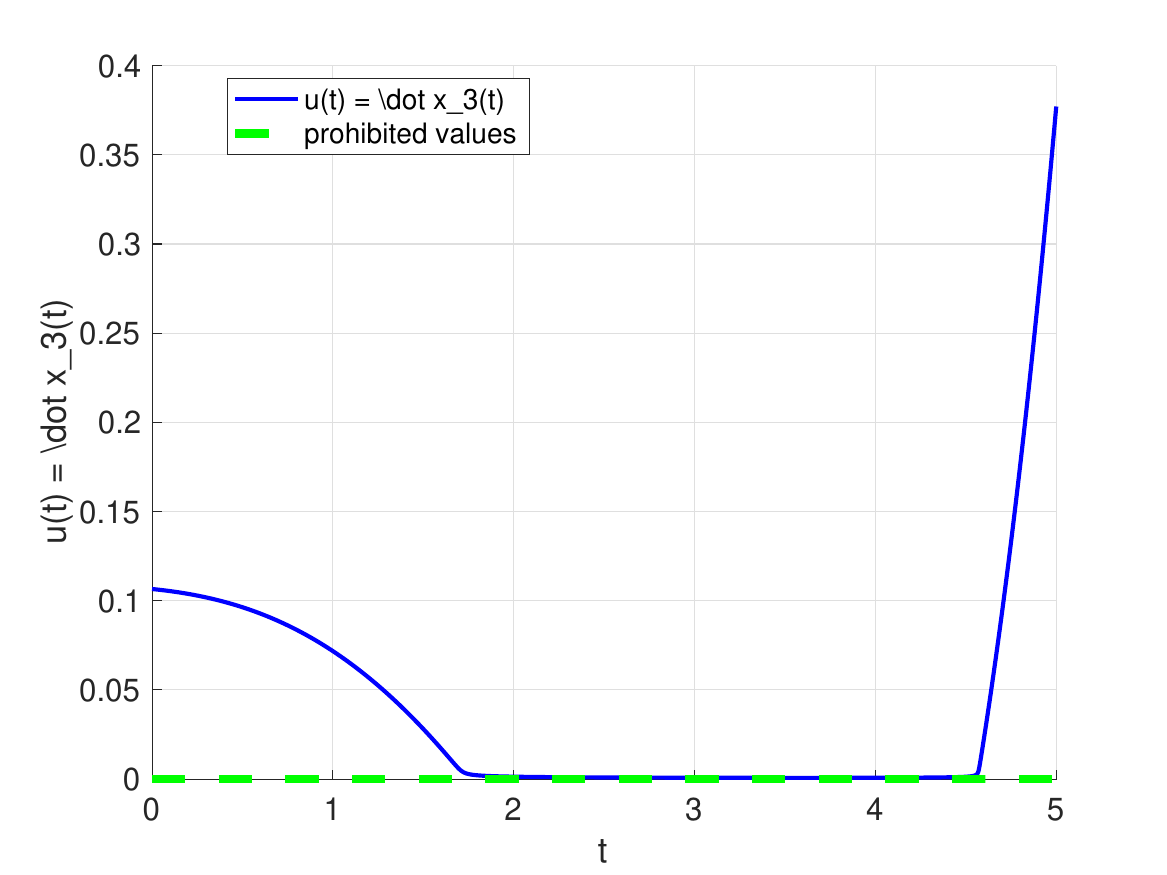,width=0.33\textwidth}}
\caption{Trajectory for input control}\label{SU345}
\end{figure*}

Fig. \ref{S3X} exhibits the results obtained for the same initial state as in Sect. \ref{exp} but with the only final condition $x_1(T) = 1$, $T = 5$. Fig. \ref{SU345}-(a) and the green disc in Fig. \ref{S3X}-(a) are a proof of success.

\begin{figure*}[!ht]
\centering
\subfigure[\footnotesize $x_1$]
{\epsfig{figure=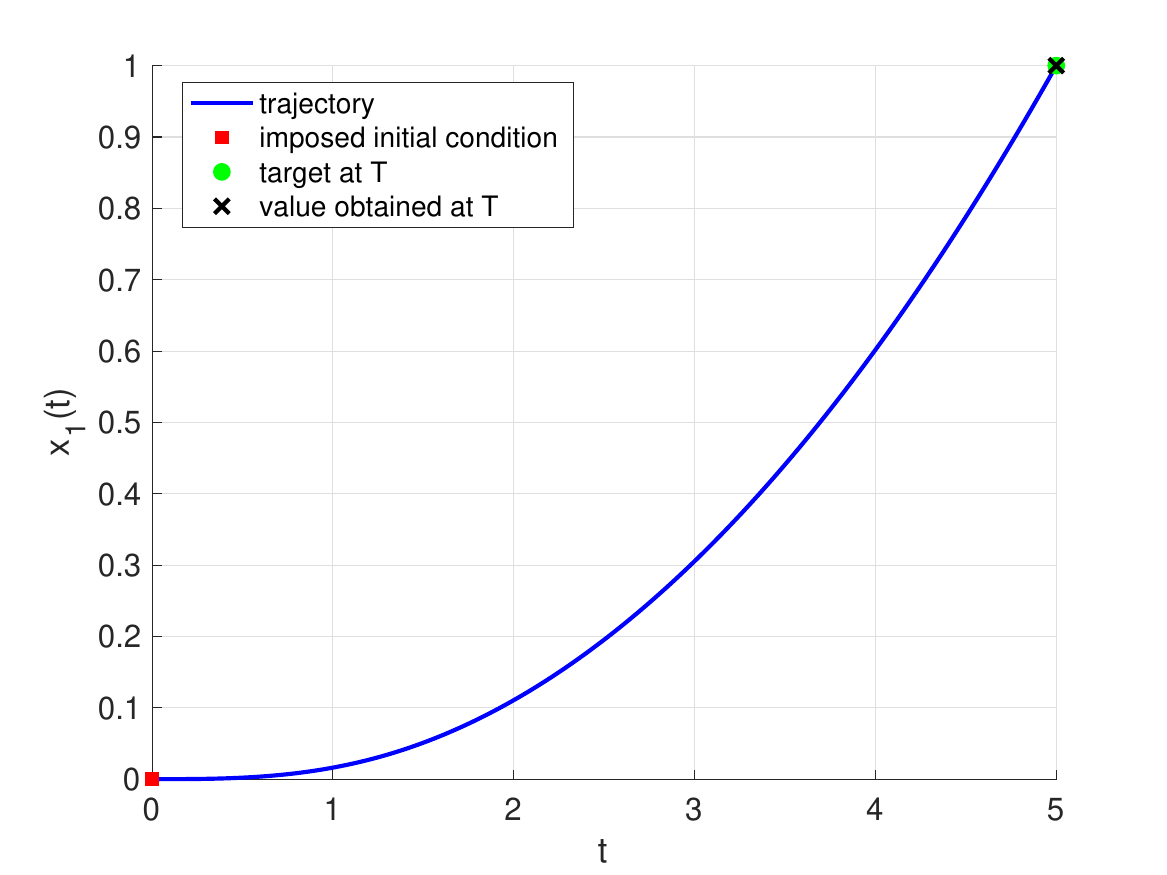,width=0.22\textwidth}}
\subfigure[\footnotesize $x_2$]
{\epsfig{figure=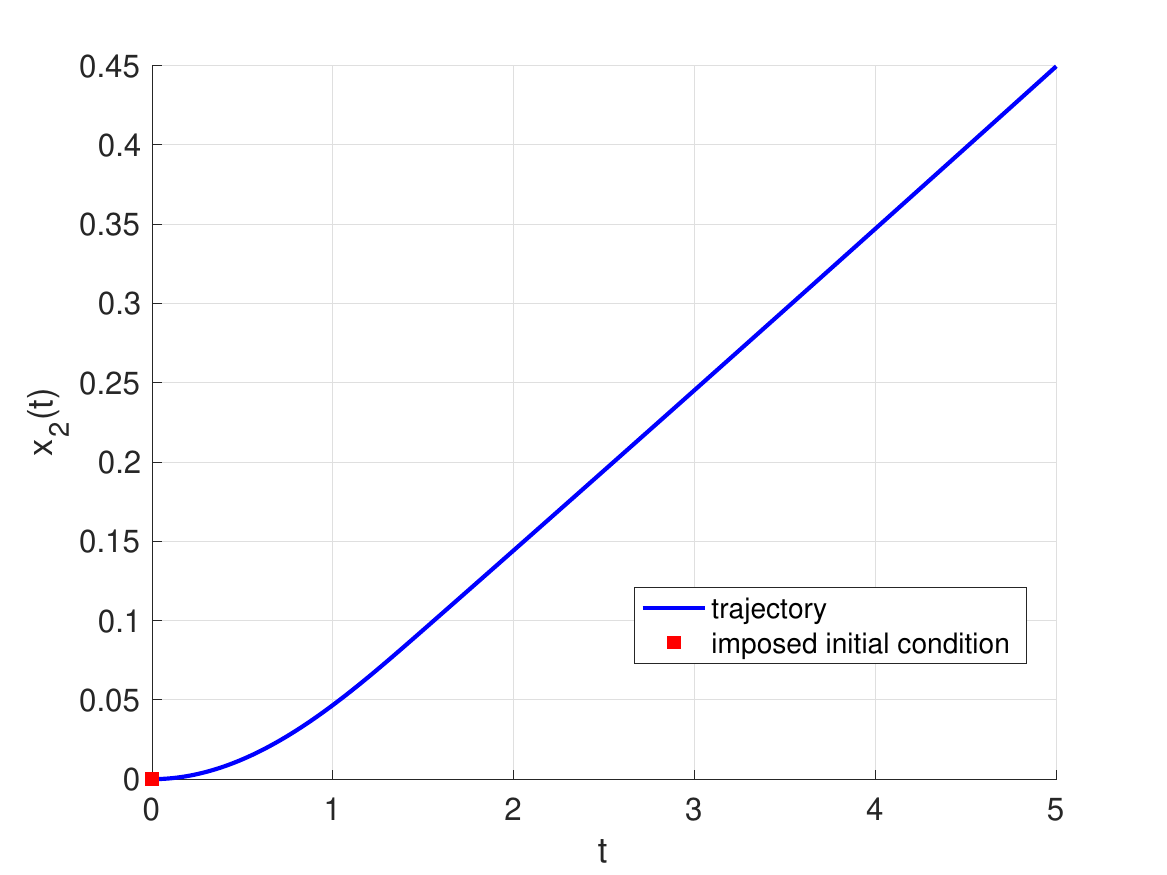,width=0.22\textwidth}}
\subfigure[\footnotesize $x_3$]
{\epsfig{figure=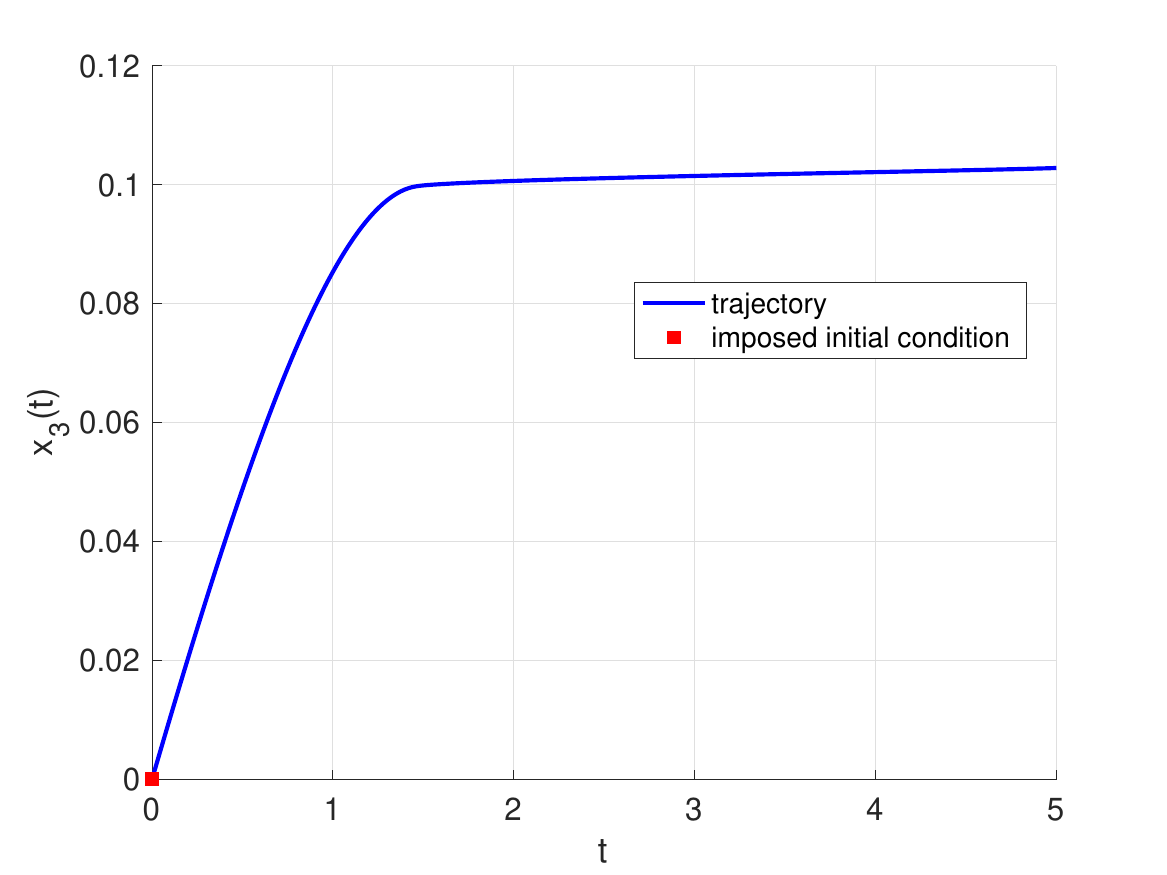,width=0.22\textwidth}}
\subfigure[\footnotesize $x_4$]
{\epsfig{figure=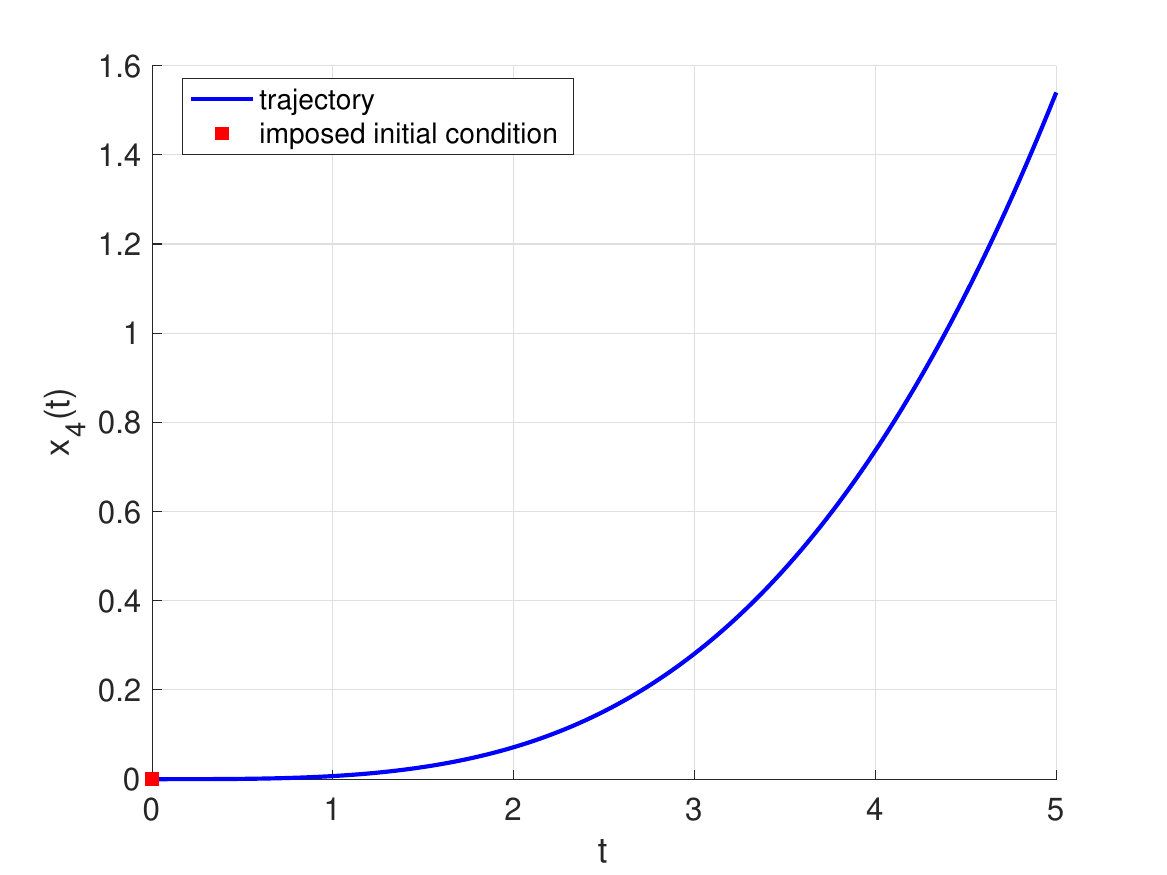,width=0.22\textwidth}}
\caption{Scenario 4: optimal trajectories for state}\label{S4X}
\end{figure*}

Replace now $\frac{1}{u^2}$ by $\frac{10^{-10}}{u^2}$. The results are displayed in Figs. \ref{S4X} and \ref{SU345}-(b). To further clarify our understanding, we will introduce an additional scenario: $x_3(T) = 0.2$, $T = 5$. Fig. \ref{S4X}, and in particular Fig. \ref{S4X}-(c) show the accessibility of $x_3(T)$. Fig. \ref{SU345}-(c) moreover confirms that $u(t)$ remains positive without being necessarily close to $0$. Those exploratory calculations confirm Sect. \ref{small} and existing results in \cite{petit}. 

\begin{figure*}[!ht]
\centering
\subfigure[\footnotesize $x_1$]
{\epsfig{figure=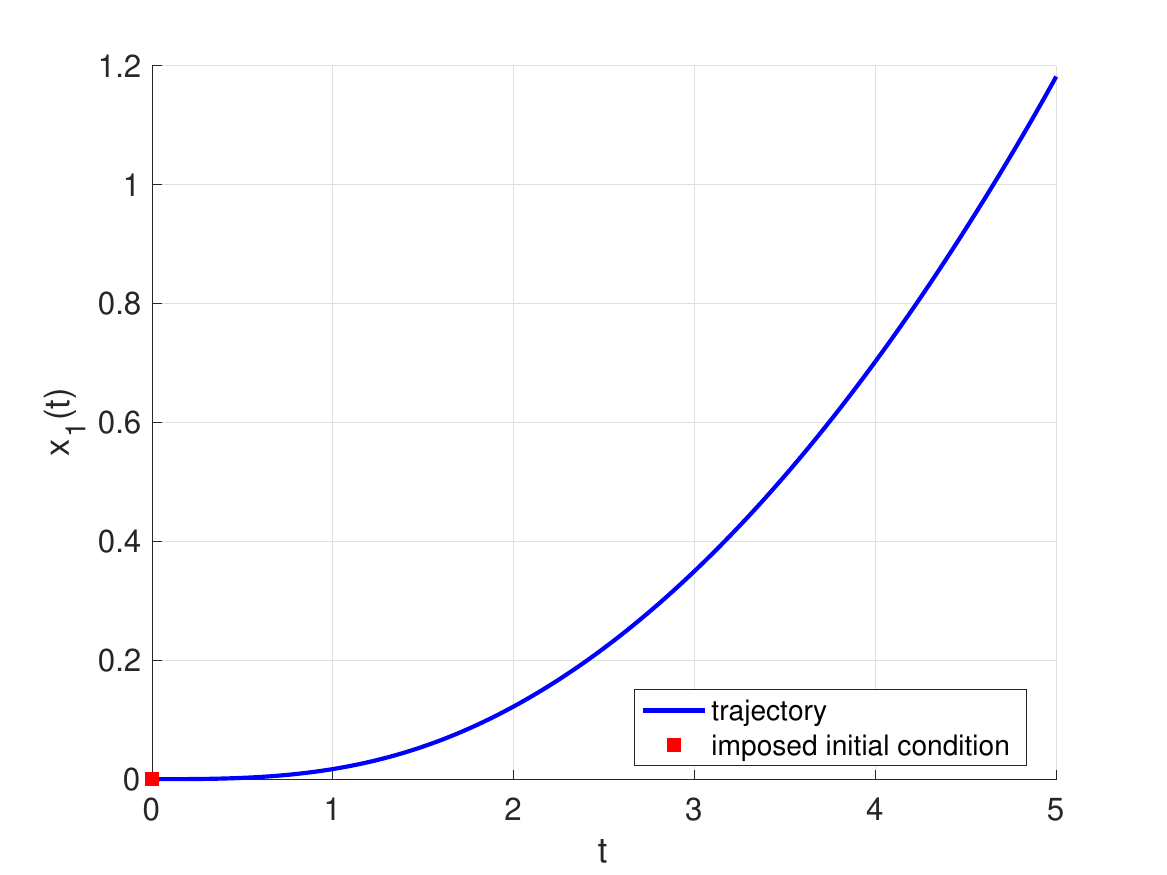,width=0.22\textwidth}}
\subfigure[\footnotesize $x_2$]
{\epsfig{figure=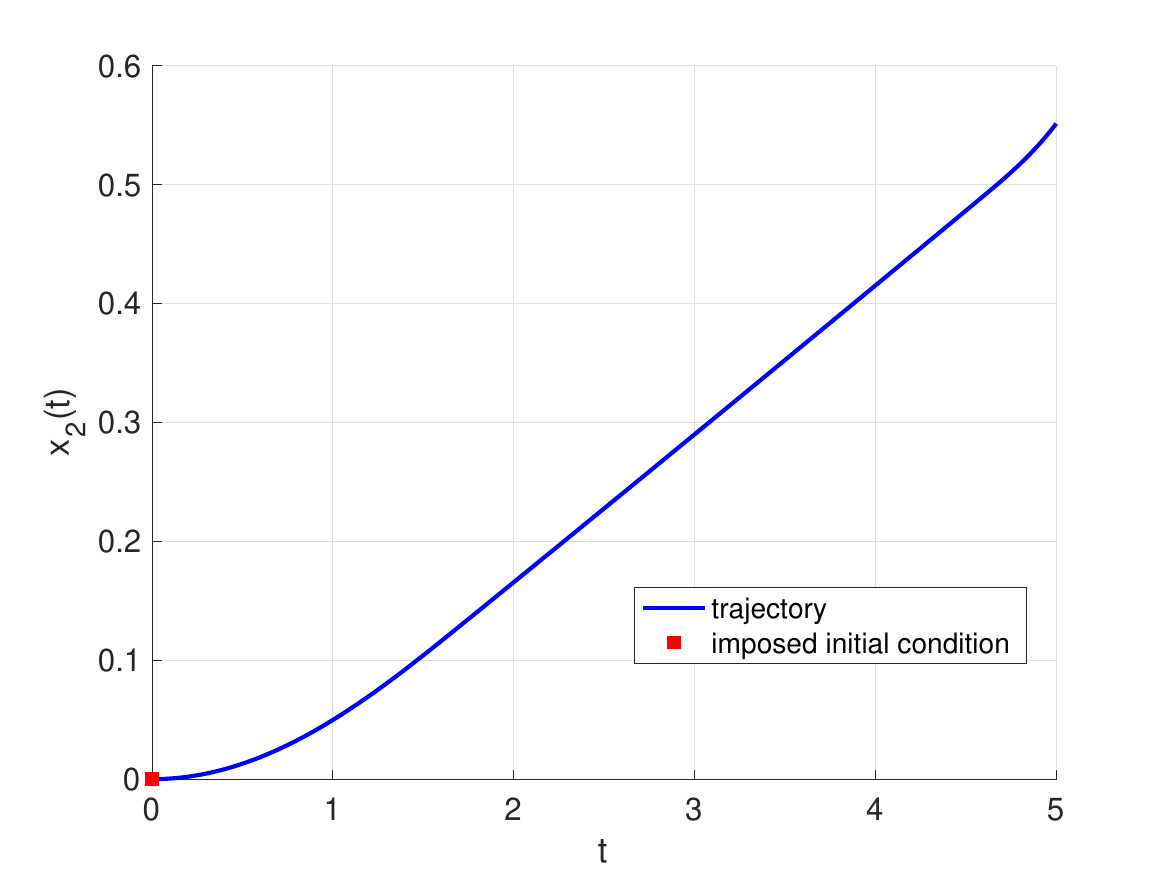,width=0.22\textwidth}}
\subfigure[\footnotesize $x_3$]
{\epsfig{figure=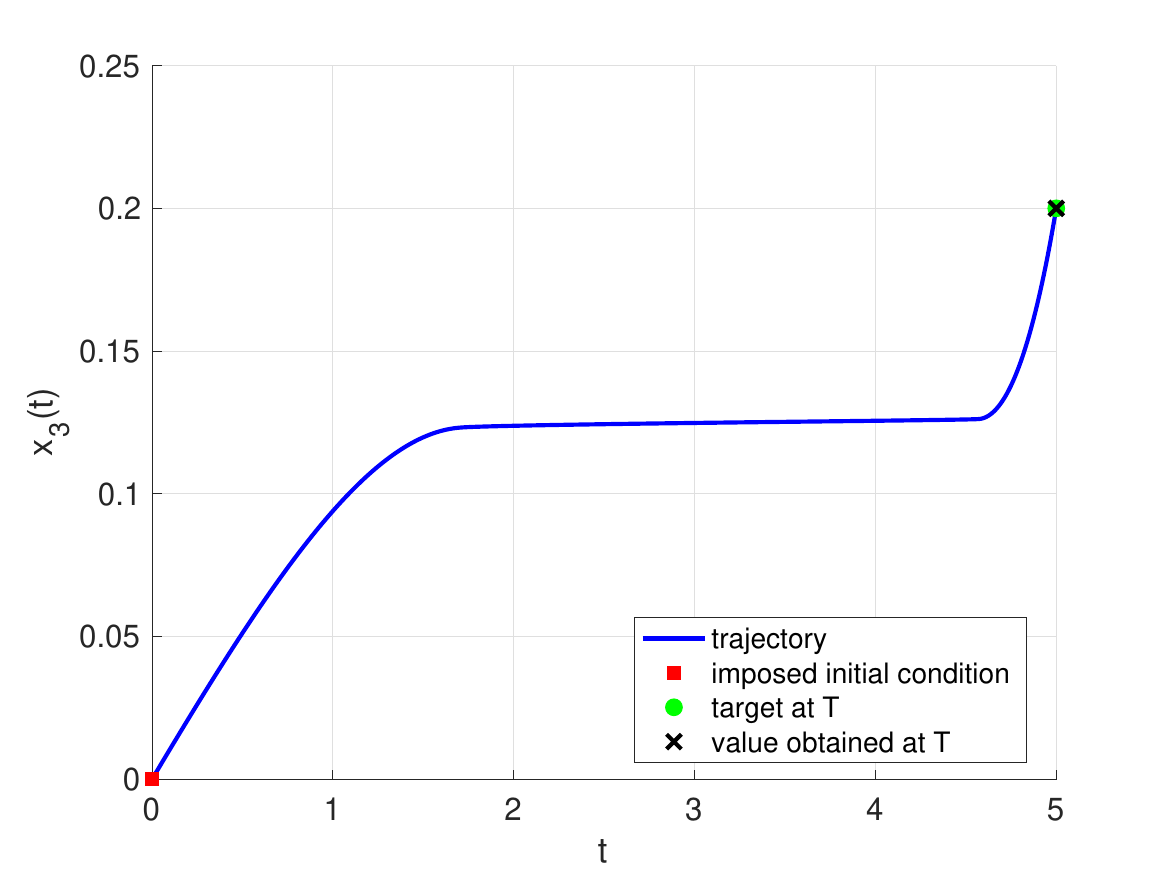,width=0.22\textwidth}}
\subfigure[\footnotesize $x_4$]
{\epsfig{figure=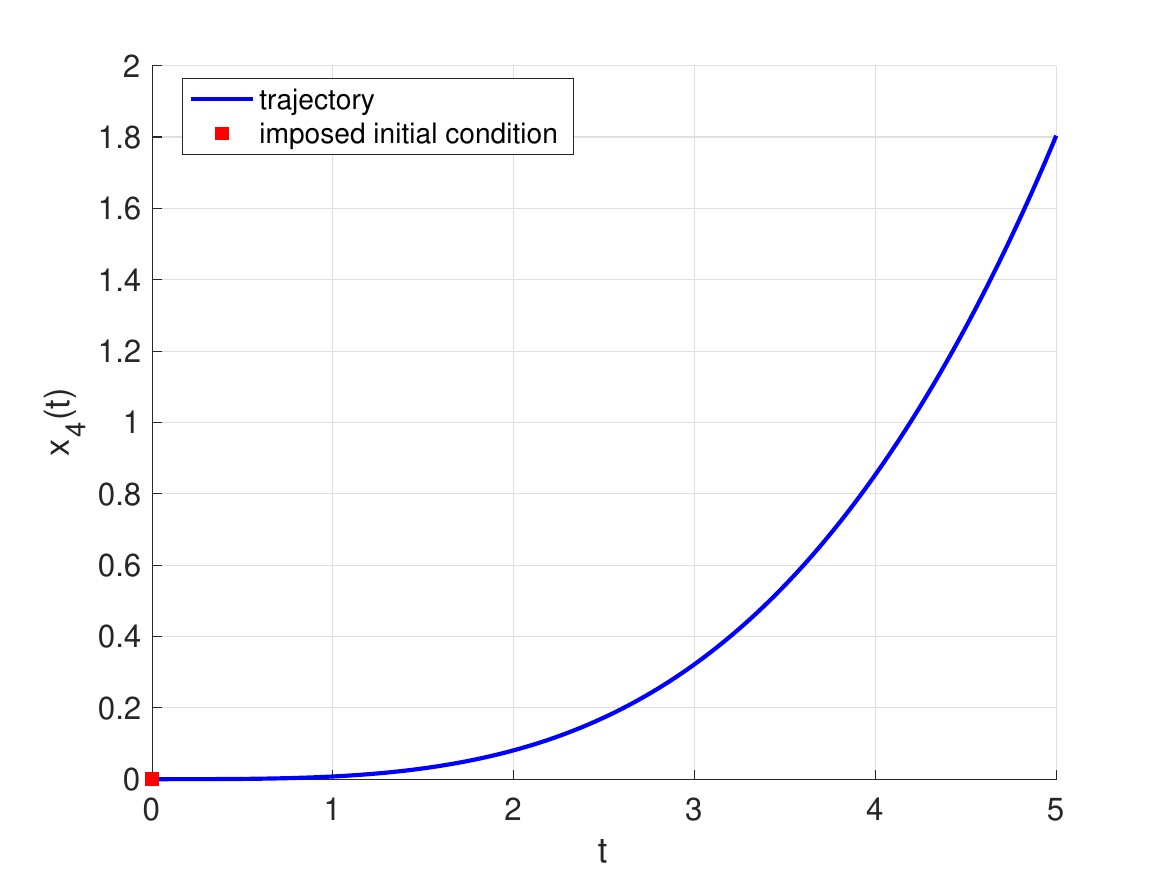,width=0.22\textwidth}}
\caption{Scenario 5: optimal trajectories for state}\label{S5X}
\end{figure*}

\section{Conclusion}\label{conclu}
Developing and implementing the tools outlined in this paper naturally require the use of computer algebra. 
Numerous publications have already explored the interplay between control theory, differential algebra, and computer algebra (see, {\it e.g.}, \cite{boulier}). The Hermite form is particularly well suited to the effective
computation of submodules and to matrix reduction over Ore polynomial
rings \cite{GK2013}. For the study of a presented
module and its structural decomposition, diagonal forms and the
Jacobson normal form play the r\^{o}le in the
noncommutative setting  of the Smith normal form \cite{LS2011}.
Control systems over Ore algebras---including questions of parametrization and flatness---have been developed in \cite{quadrat}.

A detailed comparison with standard optimal-control baselines---in particular, the Pontryagin Maximum Principle and the Hamilton--Jacobi--Bellman equation---will be presented in future work. Including concrete examples would further strengthen these contributions. References \cite{pacific,tac,hyperson} provide highly relevant starting points. Control barrier functions with ``small'' coefficients (see Remark~\ref{small}) are likely to play a key r\^{o}le.

Applications in artificial intelligence---where optimizations techniques are are often pivotal---also merit investigation. One prominent example is \emph{deep learning} (see, {\it e.g.}, \cite{zuazua,deep,liu} and the references therein). We plan to report promising results in the near future.

{\bf Acknowledgments}. The authors thank Emmanuel Tr\'elat for drawing their attention to the importance of~\cite{petit}.


\end{document}